\documentclass[12.5pt]{amsart}

\usepackage{amscd,amsmath,amsthm,amssymb}
\usepackage[left]{lineno}
\usepackage{color}
\usepackage{stmaryrd}
\usepackage[utf8]{inputenc}
\usepackage{cleveref}
\usepackage{epstopdf}
\usepackage{xcolor}

\usepackage{tikz}
\usepackage{float} 

\usepackage{mathtools}

\definecolor{verylight}{gray}{0.97}
\definecolor{light}{gray}{0.9}
\definecolor{medium}{gray}{0.85}
\definecolor{dark}{gray}{0.6}

\def\NZQ{\mathbb}               

\def\KK{{\NZQ K}}

\newcommand{\reg}{\operatorname{reg}}

\def\KK{{\NZQ K}}

\newcommand\calC{\mathcal{C}}

\renewcommand{\qedsymbol}{$\square$} 

\def\G{{\mathcal G}}

\def\0b{{\mathbf 0}}

\def\reg{{\mathbf reg}}
\def\height{\operatorname{ht}}
\def\depth{\operatorname{depth}}

\def\opn#1#2{\def#1{\operatorname{#2}}} 
\opn\chara{char} \opn\length{\ell} \opn\pd{pd} \opn\rk{rk}
\opn\projdim{proj\,dim} \opn\injdim{inj\,dim} \opn\rank{rank}
\opn\depth{depth} \opn\grade{grade} \opn\height{height}
\opn\embdim{emb\,dim} \opn\codim{codim}

\opn\Tr{Tr} \opn\bigrank{big\,rank}
\opn\superheight{superheight}\opn\lcm{lcm}
\opn\trdeg{tr\,deg}
	\opn\reg{reg} \opn\lreg{lreg} \opn\ini{in} \opn\lpd{lpd}
	\opn\size{size} \opn\sdepth{sdepth}
	\opn\link{link}\opn\fdepth{fdepth}\opn\lex{lex}
	\opn\tr{tr}
	\opn\type{type}
	\opn\gap{gap}
	\opn\arithdeg{arith-deg}
	\opn\HS{HS}
	\opn\GL{GL}
	\opn\div{div} \opn\Div{Div} \opn\cl{cl} \opn\Cl{Cl}
	\opn\Spec{Spec} \opn\Supp{Supp} \opn\supp{supp} \opn\Sing{Sing}
	\opn\Ass{Ass} \opn\Min{Min}\opn\Mon{Mon}
	\opn\Ann{Ann} \opn\Rad{Rad} \opn\Soc{Soc}\opn\Deg{Deg}
	\opn\Im{Im} \opn\Ker{Ker} \opn\Coker{Coker} \opn\Am{Am}
	\opn\Hom{Hom} \opn\Tor{Tor} \opn\Ext{Ext} \opn\End{End}
	\opn\Aut{Aut} \opn\id{id}
	
	\opn\nat{nat}
	\opn\pff{pf}
	\opn\Pf{Pf} \opn\GL{GL} \opn\SL{SL} \opn\mod{mod} \opn\ord{ord}
	\opn\Gin{Gin} \opn\Hilb{Hilb}\opn\sort{sort}
	\opn\PF{PF}\opn\Ap{Ap}
	\opn\mult{mult}
	\opn\bight{bight}
	\opn\aff{aff}
	\opn\relint{relint} \opn\st{st}
	\opn\lk{lk} \opn\cn{cn} \opn\core{core} \opn\vol{vol}  \opn\inp{inp} \opn\nilpot{nilpot}
	\opn\link{link} \opn\star{star}\opn\lex{lex}\opn\set{set}
	\opn\width{wd}
	\opn\Fr{F}
	\opn\QF{QF}
	\opn\G{G}
	\opn\type{type}\opn\res{res}
	\opn\conv{conv}
	\opn\Ind{Ind}
	\opn\gr{gr}
	
	\def\pot#1#2{#1[\kern-0.28ex[#2]\kern-0.28ex]}

	\opn\dirlim{\underrightarrow{\lim}}
	\opn\inivlim{\underleftarrow{\lim}}
	\def\Implies{\ifmmode\Longrightarrow \else
		\unskip${}\Longrightarrow{}$\ignorespaces\fi}
	\def\implies{\ifmmode\Rightarrow \else
		\unskip${}\Rightarrow{}$\ignorespaces\fi}
	\def\iff{\ifmmode\Longleftrightarrow \else
		\unskip${}\Longleftrightarrow{}$\ignorespaces\fi}

	\let\:=\colon
	\newtheorem{Theorem}{Theorem}[section]
	\newtheorem{Lemma}[Theorem]{Lemma}
	\newtheorem{Corollary}[Theorem]{Corollary}
	
	\newtheorem{Remark}[Theorem]{Remark}
	
	\newtheorem{Example}[Theorem]{Example}
	
	\newtheorem{Definition}[Theorem]{Definition}

	\newtheorem{Notation}[Theorem]{Notation}

	\def\v{\operatorname{v}} 

	\let\epsilon\varepsilon
	\let\kappa=\varkappa
	\def\qed{\ifhmode\textqed\fi
		\ifmmode\ifinner\quad\qedsymbol\else\dispqed\fi\fi}
	\def\textqed{\unskip\nobreak\penalty50
		\hskip2em\hbox{}\nobreak\hfil\qedsymbol
		\parfillskip=0pt \finalhyphendemerits=0}
	\def\dispqed{\rlap{\qquad\qedsymbol}}
	
	\opn\dis{dis}
	\def\pnt{{\raise0.5mm\hbox{\large\bf.}}}
	
	\opn\Lex{Lex}
	
\begin{document}
		\title {The $\v$-number of binomial edge ideals of Cohen-Macaulay bipartite graphs}

		\author{Wenjie Huo}
		\address{ School of Mathematical Sciences, Soochow University, Suzhou 215006, P. R. China}
		\email{wjhuo021030@stu.suda.edu.cn}
		
		\author {A. V. Jayanthan}
		\address{Department of Mathematics, Indian Institute of Technology Madras, Chennai, Tamil Nadu, 600036, India}
		\email{jayanav@iitm.ac.in}

		\author{Guangjun Zhu$^{\ast}$}
		\address{ School of Mathematical Sciences, Soochow University, Suzhou 215006, P. R. China}
		\email{zhuguangjun@suda.edu.cn; zhuguangjun2026@163.com}
		
		\thanks{ $^{\ast}$ Corresponding author.}
		


		
		

		\begin{abstract}
Bolognini et al. classified connected bipartite graphs whose binomial edge ideals are Cohen–Macaulay using two graph-theoretic operations, denoted by $\ast$ and $\circ$. In this paper, we   determine the $\mathrm{v}$-numbers of the binomial edge ideals of graphs obtained by applying either  of these operations iteratively to the basic building blocks in their classification. Moreover, we establish upper and lower bounds for the $\mathrm{v}$-number of the binomial edge ideal of a graph obtained by gluing two connected graphs along a common free vertex via the $\ast$ operation. As a consequence we obtain sharp upper and lower bounds for the v-number of Cohen-Macaulay binomial edge ideals of bipartite graphs. We also prove that for this class of graphs, the v-number is bounded above by the Castelnuovo-Mumford regularity of its quotient.
\end{abstract}
		\setcounter{tocdepth}{1}

		\maketitle
		\section{Introduction}
	Let $R = \mathbb{K}[x_1,\dots,x_n] = \bigoplus_{d \ge 0} R_d$ be the standard graded polynomial ring in $n$ variables over a field $\mathbb{K}$. For a graded ideal $I \subset R$, let $\operatorname{Ass}_R(R/I)$ denote the set of associated primes of $R/I$, and we define $\operatorname{Ass}(I)$ as its abbreviation\textcolor{red}{}. For each $\mathfrak{p} \in \operatorname{Ass}(I)$, the \emph{local} $\mathrm{v}$\emph{-number} of $I$ at $\mathfrak{p}$ is defined as
	\[
	\mathrm{v}_{\mathfrak{p}}(I) = \min\{d \ge 0 \mid \text{there exists } f \in R_d \text{ such that } (I : f) = \mathfrak{p}\}.
	\]
	The $\mathrm{v}$\emph{-number} of $I$, denoted by $\mathrm{v}(I)$, is then defined as
	\[
	\mathrm{v}(I) = \min\{\mathrm{v}_{\mathfrak{p}}(I) \mid \mathfrak{p} \in \operatorname{Ass}(I)\}.
	\]
It follows immediately from the definition that $\mathrm{v}(I) \le \mathrm{v}_{\mathfrak{p}}(I)$ for every $\mathfrak{p} \in \operatorname{Ass}(I)$.
	
		The study of the $\mathrm{v}$-number has deep roots in coding theory and algebraic geometry.  Its early precursors can be traced to the study of Cayley--Bacharach schemes and the degrees of points in finite point sets \cite{GKR}, as well as to the algebraic theory of footprint and minimum distance functions \cite{NPV}. These developments provided important foundations for the study of this invariant. Building on these ideas, the $\mathrm{v}$-number was formally introduced in \cite{CSTPV} to investigate the asymptotic behavior of the minimum distance of projective Reed--Muller-type codes, which play an important role in error correction and data transmission.
	
Since its introduction, the $\mathrm{v}$-number has attracted considerable attention in combinatorial commutative algebra, particularly in connection with monomial ideals and graph theory. A significant body of work has focused on the $\mathrm{v}$-number of monomial ideals (see \cite{BM, HZL, JV, KMT}). For squarefree monomial ideals, this invariant frequently admits a purely combinatorial description. Jaramillo and Villarreal~\cite{JV} viewed squarefree monomial ideals as edge ideals of clutters and obtained a combinatorial expression for their $\mathrm{v}$-numbers. While such an extensive study has been done for the edge ideals, and more generally for squarefree monomial ideals, not a lot of literature is available for the class of binomial edge ideals.
	
Let $n$ be a positive integer. By convention, the notation $[n]$ denotes the set $\{1, 2, \ldots, n\}$. Let $G$ be a simple graph on the vertex set $V(G)=[n]$ with edge set $E(G)$. Consider the polynomial ring $S=\KK[x_1,\ldots,x_n,y_1,\ldots,y_n]$ over a field $\KK$. The \textit{binomial edge ideal} of $G$, introduced independently in \cite{HHHKR} and \cite{O}, is the ideal of $S$ defined by
	\[
	J_G =\langle f_{ij}:=x_iy_j-x_jy_i \mid \{i, j\}\in E(G) \text{ with } i< j\rangle.
	\]
	
The $\mathrm{v}$-number of binomial edge ideals and their generalizations have been studied for several classes of graphs, including closed graphs, paths, cycles, binary trees, and crown graphs; see \cite{ASS,DJS,JS,NPV,SZ}. Ambhore et al. proved in \cite[Corollary 3.12]{ASS} that the $\mathrm{v}$-number is additive for binomial edge ideals. They conjectured that the Castelnuovo-Mumford regularity of the quotient of binomial edge ideal is an upper bound for its v-number. Such a result is known to be false in the case of monomial edge ideals, but there are no counter examples for the case of binomial edge ideals yet. 
	
An ideal $I$ in a Noetherian ring $A$ is said to be Cohen-Macaulay if $A/I$ is Cohen-Macaulay. Recall that Bolognini et al.~\cite{BMS} classified the Cohen--Macaulay binomial edge ideals of bipartite graphs by providing an explicit recursive construction in graph-theoretic terms. As basic building blocks, they introduced a family of bipartite graphs $F_p$ whose binomial edge ideals are Cohen--Macaulay. In one of their main results, they proved that a connected bipartite graph $G$ has a Cohen--Macaulay binomial edge ideal if and only if
\[
G=G_1*\cdots * G_s,
\]
where each $G_i$ is either $F_p$ for some $p\ge 1$ or a graph of the form $F_{p_1}\circ\cdots \circ F_{p_t}$ with $p_j\ge 3$ for every $j\in[t]$; see Section \ref{sec: Fpgraph} for the definitions of the operations $*$ and $\circ$. Later,  Jayanthan and Kumar~\cite{JK} computed the regularity of $S/J_G$ for this class of graphs.

Motivated by these classification and regularity results, we investigate the $\mathrm{v}$-number of binomial edge ideals associated with the same family of graphs. Our first two main results provide explicit formulas for the $\mathrm{v}$-numbers of graphs constructed using the operations $*$ and $\circ$, respectively. In these results, the blocks are arranged in a chain. The $*$ construction glues successive blocks at their end leaves. The $\circ$ construction glues the the vertices of the neighbors of leaf vertices. 

\begin{Theorem}\label{thm:1}
	Let $r$ be a positive integer and $G=F_{p_1}*\cdots*F_{p_r}$, where $p_i\geq1$ for all $i\in[r]$. Let $\lambda=|\{i:p_i\geq2\}|$ and $\mu=|\{i:p_i=1\}|$. Then
	\[
	\mathrm{v}(J_G)=2\lambda+\left\lfloor\frac{2\mu}{3}\right\rfloor.
	\]
	In particular, if every $p_i\geq2$, then $\mathrm{v}(J_G)=2r$.
\end{Theorem}

\begin{Theorem}\label{thm: 2}
	Let $r$ and $p_i$ be positive integers such that $p_i\geq3$ for each $i\in[r]$, and let $G=F_{p_1}\circ\cdots\circ F_{p_r}$. Then
	\[
	\mathrm{v}(J_G)=r+1.
	\]
\end{Theorem}
We continue our study further to understand the effect of gluing operation $*$ on v-number. We establish bounds for the $\mathrm{v}$-number of the binomial edge ideal of a graph obtained by gluing two connected graphs along a common free vertex. More precisely, we prove the following result.
\begin{Theorem}\label{thm:3}
	For each $i\in[2]$, let $G_i$ be a connected graph with at least two vertices. Suppose that $V(G_1)\cap V(G_2)=\{v\}$, where $v$ is a free vertex of $G_1$ and $G_2$. Let $G=G_1\cup_v G_2$.
    Then
	\begin{enumerate}
		\item[(1)] For each $T_1\in\mathcal{C}(G_1)$ and each $T_2\in\mathcal{C}(G_2)$, we have
		\[
		\mathrm{v}_{T_1\cup T_2}(J_G)\leq\mathrm{v}_{T_1}(J_{G_1})+\mathrm{v}_{T_2}(J_{G_2})+1.
		\]
		In particular, $\mathrm{v}(J_G)\leq\mathrm{v}(J_{G_1})+\mathrm{v}(J_{G_2})+1$.
		\item[(2)] For any $T\in\mathcal{C}(G)$ with $v\in T$, set $T_i=T\cap(V(G_i)\setminus\{v\})$ for $i\in[2]$. We have $T_i\in\mathcal{C}(G_i)$ and
		\[
		\mathrm{v}_T(J_G)\geq\mathrm{v}_{T_1}(J_{G_1})+\mathrm{v}_{T_2}(J_{G_2}).
		\]
		\item[(3)] For $T=T_1\cup T_2\in\mathcal C(G)$ with $v\notin T$, set $a_i=\mathrm v_{T_i}(J_{G_i})$ for $i\in[2]$, where $T_i=T\cap V(G_i)$. Then
	\[\mathrm v_T(J_G)\ge\max\left\{a_1,a_2,\left\lceil\frac{2(a_1+a_2)}{3}\right\rceil\right\}.\]
	In particular,
			\[
		\mathrm{v}(J_G)\geq\max\left\{s_1,s_2,\left\lceil\frac{2(s_1+s_2)}{3}\right\rceil\right\},
		\]
		where $s_i=\mathrm{v}(J_{G_i})$ for $i\in[2]$.
	\end{enumerate}
\end{Theorem}
As an immediate consequence of these results, we obtain a sharp upper and lower bound for the v-number of Cohen-Macaulay binomial edge ideals of bipartite graphs. We further show that the upper bound we obtain is, in fact, bounded above by the Castelnuovo-Mumford regularity of the quotient, proving the conjecture of Ambhore-Saha-Sengupta for the case of Cohen-Macaulay binomial edge ideals of bipartite graphs.

The paper is organized as follows. Section \ref{sec:prelim} introduces the basic definitions and results in the literature that are used throughout the paper. In this section, we also prove some elementary technical lemmas. In Section \ref{sec: Fpgraph}, we determine the $\mathrm{v}$-numbers of the binomial edge ideals associated with graphs constructed from the families $F_p$ via the operations $*$ and $\circ$. Finally, in Section \ref{sec:clique}, we establish upper and lower bounds for the $\mathrm{v}$-number of the binomial edge ideal of a graph obtained by gluing two graphs along a common free vertex via the operation $*$. 
As a consequence, we obtain sharp upper and lower bounds for the v-number of Cohen-Macaulay binomial edge ideals of bipartite graphs. We also prove that for this class of graphs, the v-number is bounded above by the Castelnuovo-Mumford regularity of its quotient.

\section{Preliminaries}
\label{sec:prelim}

We collect the graph-theoretic and algebraic preliminaries needed in the subsequent sections.

In this paper, all graphs are \emph{finite} and \emph{simple} (that is, they have no loops or multiple edges). Unless otherwise stated, $G$ is a connected graph with at least two vertices. We denote its vertex set and edge set by $V(G)$ and $E(G)$, respectively. 
For $A\subseteq V(G)$, we write $G[A]$ for the induced subgraph of $G$ on $A$, and set $G\setminus A=G[V(G)\setminus A]$. A subset $C\subseteq V(G)$ is a \emph{clique} if $G[C]$ is complete. A clique is said to be maximal if it is maximal with respect to inclusion. A vertex $v$ is said to be a \emph{free vertex} if there is a unique maximal clique containing $v$.
A subset $D\subseteq V(G)$ is called a \emph{connected dominating set} of $G$ if $G[D]$ is connected and every vertex in $V(G)\setminus D$ is adjacent to at least one vertex in $D$. The minimum cardinality of such a set is the \emph{connected domination number} of $G$, denoted by $\gamma_c(G)$.
For each vertex $v\in V(G)$, the \emph{neighborhood} of $v$ is defined as $N_G(v) = \{u \in V(G) \mid \{u, v\} \in E(G)\}$, and we write $N_G[v] = N_G(v) \cup \{v\}$. A vertex $v$ is called a \emph{leaf} if $|N_G(v)|=1$. 
Suppose $G$ is a graph and $G_1, G_2$  be induced subgraphs of $G$ such that $V(G_1) \cup V(G_2) = V(G), V(G_1) \cap V(G_2) = \{v\}$ and $E(G) = E(G_1) \cup E(G_2)$. In this case, we say that $G$ is obtained by gluing $G_1$ and $G_2$ along the vertex $v$ and denote this by $G = G_1 \cup_v G_2$.
\begin{Definition}
	\label{def:colon1}
	Let   $G = (V(G), E(G))$ be a simple graph. For a vertex $v \in V(G)$, the graph $G_v$ is defined by $V(G_v) = V(G)$ and
	\[
	E(G_v) = E(G) \cup \{\{i, j\} \mid i, j \in N_G(v), i \neq j\}.
	\]
\end{Definition}

For a subset $A\subseteq V(G)$, let $N_G(A)=\bigcup\limits_{v\in A}N_G(v)$ and $N_G[A]=N_G(A)\cup A$.				

\begin{Lemma}[{\cite[Proposition 3.1]{ASS}}]
	\label{lem:colon}
	Let $G$ be a simple graph on $[n]$. Then for any vertex $v \in [n]$,
	\[
	(J_G : x_v) = J_{G_v} \quad \text{and} \quad (J_G : y_v) = J_{G_v}.
	\]
\end{Lemma}

Let $c(G)$ denote the number of connected components of $G$. A vertex $v \in V(G)$ is a \emph{cut vertex} if $c(G) < c(G \setminus v)$. For $T \subseteq V(G)$,  for convenience, we write $c(T) = c(G \setminus T)$, and $T$ has the \emph{cut point property} if every $v \in T$ is a cut vertex of $G \setminus (T \setminus \{v\})$. Define $\mathcal{C}(G) = \{\emptyset\} \cup \{T\subseteq V(G)\mid T\text{ has the cut point property}\}$. Throughout this paper, each member of $\mathcal C(G)$ is called a \emph{cut set}. For each $T \subseteq [n] = V(G)$, we define the ideal in $S$ as
\[
P_T(G) := (x_i, y_i : i \in T) + J_{\widetilde{G_1}} + \cdots + J_{\widetilde{G_{c(T)}}}
\]
where $G_1, \dots, G_{c(T)}$ are the connected components of $G \setminus T$, and $\widetilde{G_i}$ is the complete graph on $V(G_i)$ for $i = 1, \dots, c(T)$. It is well known that $J_G$ is radical and that $\operatorname{Ass}(J_G) = \{P_T(G) \mid T \in \mathcal{C}(G)\}$ (see \cite{HHHKR}), and the local $\mathrm{v}$-number of $J_G$ with respect to $P_T(G)$ is denoted by $\mathrm{v}_T(J_G)$.

\begin{Remark}
\label{complete}
For a homogeneous  prime ideal $\mathfrak{p}$ in $S$, $(\mathfrak{p} : 1) = \mathfrak{p}$ and hence $\mathrm{v}(\mathfrak{p}) = 0$.
	If $G$ is a disjoint union of complete graphs, then
	$J_G=P_\emptyset(G)$ is a homogeneous prime ideal.
	Hence $\mathrm{v}(J_G)=0$. In particular, for the complete graph $K_n$, $\mathrm{v}(J_{K_n})=0$.
\end{Remark}



We endow the polynomial ring $S=\KK[x_1,\ldots,x_n,y_1,\ldots,y_n]$ with a $\mathbb Z^n$-graded structure defined by
\[
	\deg_{\mathbb Z^n}(x_i)=\deg_{\mathbb Z^n}(y_i)=\mathbf e_i\quad\text{for each }i\in[n],
\]
where $\mathbf e_i=(0,\ldots,0,1,0,\ldots,0)\in\mathbb Z^n$ is the $i$-th unit vector. In particular, for any monomial $u=\prod_{i=1}^n x_i^{a_i}y_i^{b_i}$, we have
\[
\deg_{\mathbb Z^n}(u)=\sum_{i=1}^n(a_i+b_i)\mathbf e_i.
\]
Thus, the variables $x_i$ and $y_i$ have the same degree. For a $\mathbb{Z}^n$-homogeneous polynomial $f$, we denote
by $\deg(f)$ its total degree and, for each $i\in[n]$, by $\deg_i(f)$ the $i$-th component of its $\mathbb{Z}^n$-degree. Equivalently, $\deg_i(f)$ is the total degree in the variables $x_i$ and $y_i$ of every monomial appearing in $f$. For a subset $A\subseteq V(G)$,
we further define
\[
\deg_A(f)=\sum_{i\in A}\deg_i(f).
\]
The following lemma shows that, in computing the local $\mathrm{v}$-number, we may restrict our attention to polynomials that are homogeneous with respect to the above $\mathbb{Z}^n$-grading.

   \begin{Lemma}
	\label{lem:huo}
	Let $G$ be a simple graph and $J_G$ its binomial edge ideal. For any $T\in\mathcal{C}(G)$, let $f\in S$ be a homogeneous
	polynomial such that $(J_G:f)=P_T(G)$. Then $f\notin P_T(G)$, and   $f\in P_{T'}(G)$ for each $T'\in\mathcal{C}(G)\setminus\{T\}$.
Moreover, there exists a $\mathbb{Z}^n$-homogeneous	component $f_\alpha$ of $f$ such that
		\[
		\deg(f_\alpha)=\deg(f)\quad\text{and}\quad (J_G:f_\alpha)=P_T(G).
		\]
\end{Lemma}
\begin{proof}
	Suppose first that $f\in P_T(G)$. Since $(J_G:f)=P_T(G)$, this implies that $f^2\in J_G$. As $J_G$ is radical, we obtain $f\in J_G$, 
	and hence $(J_G:f)=S$, contradicting the fact that $P_T(G)$ is a proper prime ideal. Thus $f\notin P_T(G)$.
	
	Now suppose that there exists a $T'\in\mathcal{C}(G)\setminus\{T\}$ such that $f\notin P_{T'}(G)$. Since $P_{T'}(G)$ is prime, we have
$(P_{T'}(G):f)=P_{T'}(G)$.  As $J_G\subseteq P_{T'}(G)$, it follows that $P_T(G)=(J_G:f)\subseteq(P_{T'}(G):f)=P_{T'}(G)$.
	Both $P_T(G)$ and $P_{T'}(G)$ are distinct minimal prime ideals of the radical ideal $J_G$, so neither can contain the other. This is a contradiction.	Therefore, $f\in P_{T'}(G)$ for each $T'\in\mathcal{C}(G)\setminus\{T\}$.
	
	It remains to prove the last assertion. Recall that
	\[
	J_G=\bigcap_{U\in\mathcal{C}(G)}P_U(G).
	\]
	Each ideal $P_U(G)$ is homogeneous with respect to the above $\mathbb{Z}^n$-grading. Indeed, its generators consist of variables and binomials of the form	$x_i y_j-x_j y_i$, which are homogeneous in this grading.
	
	Write the $\mathbb{Z}^n$-homogeneous decomposition of $f$ as $f=\sum_\alpha f_\alpha$.
	Since $f$ is homogeneous with respect to the above $\mathbb{Z}^n$-grading, each nonzero component $f_\alpha$ is also homogeneous with respect to this grading. In particular, $\deg(f_\alpha)=\deg(f)$.

	By the first part of the lemma, $f\notin P_T(G)$.
	Hence there exists a component $f_\alpha$ such that
	$f_\alpha\notin P_T(G)$. On the other hand, we have
	already shown that
	\[
	f\in P_U(G)
	\quad\text{for every }U\in\mathcal{C}(G)\setminus\{T\}.
	\]
	Since each $P_U(G)$ is homogeneous with respect to the
	$\mathbb{Z}^n$-grading, every multihomogeneous component
	of $f$ belongs to $P_U(G)$. In particular,
	\[
	f_\alpha\in P_U(G)
	\quad\text{for every }U\ne T.\qquad \qedhere
	\]
\end{proof}

 \begin{Lemma}\label{lem:cutcomponents}
	Let $G=(V(G),E(G))$ be a simple graph. Let $\emptyset\ne U\subseteq V(G)$ and  let $H_1,\ldots,H_q$ be all the connected components of $G\setminus U$. For any $v\in U$, let
	\[
	\nu_U(v)=\bigl\{j\in[q]:N_G(v)\cap V(H_j)\ne\emptyset\}.
	\]
	Then $U\in\mathcal C(G)$ if and only if $|\nu_U(v)|\ge2$ for each $v\in U$.
	
Furthermore, if $v\in U, ~U\subseteq U'\subseteq V(G)$ and $N_G(v)\cap(U'\setminus U)=\emptyset$, then $|\nu_{U'}(v)|\ge|\nu_U(v)|$.
\end{Lemma}
\begin{proof}
	By the definition of the cut point property, $U\in\mathcal{C}(G)$ if and only if, for every $v\in U$, the vertex $v$ is a cut vertex of $G\setminus(U\setminus \{v\})$. The connected components of $G\setminus(U\setminus \{v\})$ are obtained by adjoining $v$ to the components of $G\setminus U$ that contain a neighbor of $v$. Removing $v$ increases the number of connected components precisely when $v$ has neighbors in at least two distinct components of $G\setminus U$. This is equivalent to $|\nu_U(v)|\ge2$, proving the first assertion.
	
	For the second assertion, let  $H'_1,\ldots,H'_{q'}$  be the connected components of $G\setminus U'$. Since $U\subseteq U'$, every component $H'_k$ is contained in some component of $G\setminus U$. Moreover, the condition   $N_G(v)\cap(U'\setminus U)=\emptyset$ ensures that every neighbor of $v$ in $G\setminus U$ remains in $G\setminus U'$. Consequently, for each component $H_j$ of $G\setminus U$ that is counted by $\nu_U(v)$, there is at least one component of $G\setminus U'$ contained in $H_j$ and adjacent to $v$. Since distinct components of $G\setminus U$ contain disjoint sets of vertices, the components obtained in this way are distinct. Hence	$|\nu_{U'}(v)|\ge|\nu_U(v)|$, as desired.
\end{proof}

Finally, we recall a result describing the cut sets of a graph obtained by gluing two graphs along a common vertex that is free in both graphs. This result will be used in the study of the local $\mathrm{v}$-numbers under the gluing operation.
\begin{Lemma}\em{(\cite[Lemma 2.3]{RR})}
	\label{cutset}
For each $i\in[2]$, let $G_i$ be a connected graph with at least two vertices. Suppose that $V(G_1)\cap V(G_2)=\{v\}$, where $v$ is a free vertex of $G_1$ and $G_2$. Let $v \in F_i$, $F_i$ is the maximal clique in $G_i$, for $i\in [2]$, and $G=G_1\cup_v G_2$.  Then
	\[
	\mathcal{C}(G) = \mathcal{A} \cup \mathcal{B},
	\]
	where
	\[
	\mathcal{A} = \{T \subset V(G) \mid T = \alpha_1 \cup \alpha_2, \alpha_i \in \mathcal{C}(G_i) \text{ for } i = 1, 2\},
	\]
	and
	\[
	\mathcal{B} = \{T \subset V(G) \mid T = \alpha_1 \cup \alpha_2 \cup \{v\}, \alpha_i \in \mathcal{C}(G_i) \text{ and } F_i \not\subseteq \alpha_i \cup \{v\} \text{ for } i = 1, 2\}.
	\]
\end{Lemma}

\smallskip
\section{Study of $F_p$ graphs}
\label{sec: Fpgraph}
In this section, we study graphs constructed from the family $F_p$ by means of the operations $*$ and $\circ$, and determine the corresponding $\mathrm{v}$-numbers of their binomial edge ideals.
\begin{Definition}\label{def:Fp}
	\label{Fp}
	For an integer $p\ge 1$, let $F_p$ denote the graph on the vertex set $[2p]$ with the edge set
	\[
E(F_p)=\bigl\{\{2i,2j-1\}\mid 1\le i\le j\le p\bigr\}.
\]
\end{Definition}

As shown by Bolognini et al.~\cite{BMS}, the graphs $F_p$ serve as building blocks in the classification of bipartite graphs with Cohen--Macaulay binomial edge ideals. We recall the two gluing operations introduced in that work.

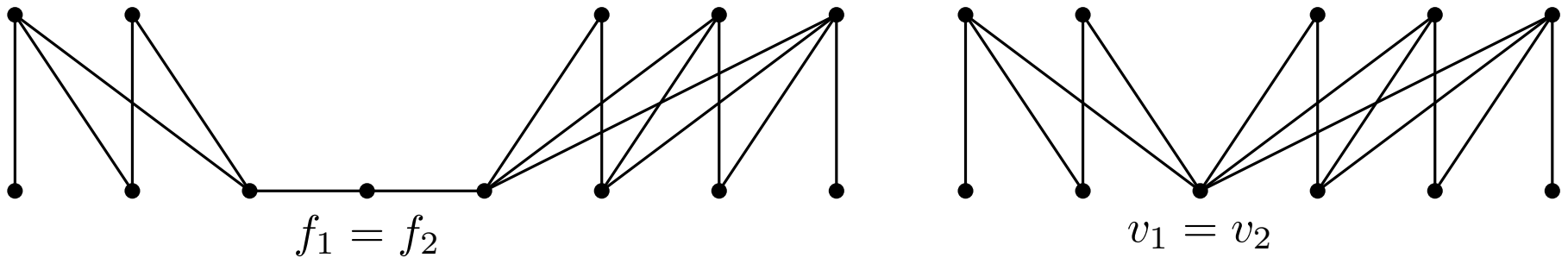
\begin{figure}[H]
			\centering
			\begin{tikzpicture}[x=0.90cm,y=0.90cm,line width=0.6pt,line cap=round]
				\begin{scope}
					\foreach \i in {0,1,5,6,7}
					\coordinate (at\i) at (\i,1.5);
					\foreach \i in {0,...,7}
					\coordinate (ab\i) at (\i,0);
					\foreach \u/\v in {0/0,0/1,0/2,1/1,1/2}
					\draw (at\u) -- (ab\v);
					\draw (ab2) -- (ab3) -- (ab4);
					\foreach \u/\v in {5/4,6/4,7/4,5/5,6/5,7/5,6/6,7/6,7/7}
					\draw (at\u) -- (ab\v);
					\foreach \i in {0,1,5,6,7}
					\fill (at\i) circle[radius=1.7pt];
					\foreach \i in {0,...,7}
					\fill (ab\i) circle[radius=1.7pt];
					\node at (3,-0.38) {$f_1=f_2$};
					\node at (3.5,-1.38) {(a) The graph $F_3\ast F_4$.};
				\end{scope}
				
				\begin{scope}[xshift=7.29cm]
					\foreach \i in {0,1,3,4,5}
					\coordinate (bt\i) at (\i,1.5);
					\foreach \i in {0,...,5}
					\coordinate (bb\i) at (\i,0);
					\foreach \u/\v in {0/0,0/1,0/2,1/1,1/2,3/2,4/2,5/2,3/3,4/3,5/3,4/4,5/4,5/5}
					\draw (bt\u) -- (bb\v);
					\foreach \i in {0,1,3,4,5}
					\fill (bt\i) circle[radius=1.7pt];
					\foreach \i in {0,...,5}
					\fill (bb\i) circle[radius=1.7pt];
					\node at (2,-0.38) {$v_1=v_2$};
					\node at (2.5,-1.38) {(b) The graph $F_3\circ F_4$.};
				\end{scope}
			\end{tikzpicture}
			\
			\caption{The operations $\ast$ and $\circ$.}
			\label{fig:graph-operations}
		\end{figure}

{\bf Gluing via the $\ast$ operation:} For $i=1,2$, let $G_i$ be a graph with a free vertex $f_i$. We denote by $G=(G_1,f_1)\ast(G_2,f_2)$ the graph obtained by  identifying $f_1$ and $f_2$. See Figure~\ref{fig:graph-operations}(a).

{\bf Gluing via the $\circ$ operation:}  For $i=1,2$, let $G_i$ be a graph with a leaf $f_i$ and  $v_i$ its neighbor. We denote by $G=(G_1,f_1)\circ(G_2,f_2)$ the graph obtained by deleting $f_1$ and $f_2$ and  identifying $v_1$ with $v_2$. See Figure~\ref{fig:graph-operations}(b).

		\vspace{0.5cm}
		
		We first consider the $\mathrm{v}$-number of the graph obtained by iteratively applying the $*$ operation to $F_{p_1},\ldots,F_{p_r}$, where $r\ge1$.
		\begin{Notation}
			\label{Notation1}
			Let $r$ be a positive integer and $G=F_{p_1}*\cdots*F_{p_r}$, where $p_i\ge 1$  for all $i\in [r]$. For  convenience, we assume that the vertex set of $	F_{p_i}$ is
			\[
			V(F_{p_i})=\{z_{i,1},\ldots,z_{i,2p_i}\}
			\]
			where   $z_{i,1}<\cdots<z_{i,2p_i}$ and the edge set  of $	F_{p_i}$ is
			\[
			E(F_{p_i})=\{\{z_{i,2j},z_{i,2k-1}\}:1\leq j\leq k\leq p_i\}.
			\]
For each $i\in[r]$, set $s_i=z_{i,1}$ and $t_i=z_{i,2p_i}$. 	For $1\le i<r$, identify $t_i$ with $s_{i+1}$.
List the resulting distinct vertices as $w_1<\cdots<w_n$ by reading the blocks in order, keeping the order within each block and listing
each identified vertex once. Let $S=\KK[x_w,y_w\mid w\in V(G)]$ be endowed with the lexicographic order $<$ induced by
			\begin{align*}
	x_{w_1}>\cdots>x_{w_n}>y_{w_1}>\cdots>y_{w_n}.
			\end{align*}
			For each  $p_i\geq2$,  let $A_i=\{z_{i,2},z_{i,4},\ldots,z_{i,2p_i-2}\}$, $B_i=\{z_{i,3},z_{i,5},\ldots,z_{i,2p_i-1}\}$ and $W_i=A_i\sqcup B_i$. Then these $W_i$ are pairwise disjoint.
			Let $a_i=z_{i,2}$ and $b_i=z_{i,2p_i-1}$. Then  $N_G(a_i)=B_i\cup\{s_i\}$ and $N_G(b_i)=A_i\cup\{t_i\}$.
			Let $C=\{a_i,b_i\mid  p_i\ge2\}\cup \{t_i\mid i\in [r-1]\}$ and $\Gamma=\{t_i\mid i\in [r-1]\}$.  If $C\ne\emptyset$, then the induced subgraph $G[C]$ is a path.
		\end{Notation}

We begin with two lemmas describing the cut sets of $G$ and the behavior of certain initial ideals.

\begin{Lemma}\label{lem:cuts}
	Let $r$ be a positive integer and $G=F_{p_1}*\cdots*F_{p_r}$, where $p_i\ge1$ for all $i\in[r]$. Suppose that
	$T\in\mathcal C(G)$.  Fix $i\in[r]$ such that $p_i\ge2$. Then the following assertions hold.
	\begin{enumerate}
		\item If $\{a_i,b_i\}\cap T=\emptyset$,  then $T\cap W_i=\emptyset$.
		\item If $A_i\subseteq T$, then $T\cap B_i=\emptyset$;  similarly, if $B_i\subseteq T$, then $T\cap A_i=\emptyset$.
	\end{enumerate}
\end{Lemma}
\begin{proof}
	The assertions are immediate when $T=\emptyset$, so we may assume throughout the proof that $T\ne\emptyset$.
	
	(1)  Suppose  $\{a_i,b_i\}\cap T=\emptyset$. Let $H$ be the connected component of $G\setminus T$ containing
	the edge $\{a_i,b_i\}$. Then, $W_i\setminus T\subseteq V(H)$.  Suppose, to the contrary, that $T\cap W_i\ne\emptyset$. Choose a vertex $u\in T\cap W_i$. Since $\{a_i,b_i\}\cap T=\emptyset$,   we have $u\notin \{a_i,b_i\}$. Hence $N_G(u)\subseteq W_i$. Thus
	\[
	N_G(u)\setminus T \subseteq W_i\setminus T \subseteq V(H)
	\]
	This implies $|\nu_T(u)|\le1$, a contradiction to $T \in \mathcal{C}(G)$ by Lemma \ref{lem:cutcomponents}. Therefore,  $T\cap W_i=\emptyset$.

	(2)  By symmetry, it suffices to prove the assertion when $A_i\subseteq T$. Suppose, to the contrary, that $T\cap B_i\ne\emptyset$. For any $u\in T\cap B_i$, we have $N_G(u)\subseteq  A_i\cup\{z_{i,2p_i}\}$.
	Since $A_i\subseteq T$,  it follows that $N_G(u)\setminus T\subseteq\{z_{i,2p_i}\}$, which implies  $|\nu_T(u)|\le1$, a contradiction to $T \in \mathcal{C}(G)$ by Lemma \ref{lem:cutcomponents}.
\end{proof}

\begin{Lemma}\label{lem:cuts1}
	Let $r$ be a positive integer and $G=F_{p_1}*\cdots*F_{p_r}$, where $p_i\ge1$ for all $i\in[r]$. Suppose that $T\in\mathcal C(G)$, 
	$M=T\cap C$, and $D=C\setminus N_{G[C]}[M]$, where $C$ is  defined as in  Notation	\ref{Notation1}. If $D\ne \emptyset$, then  $T\cup\{d\}\in\mathcal C(G)$ for any $d\in D$.
\end{Lemma}
\begin{proof} Fix $d\in D$. By the chain structure in Notation~\ref{Notation1}, $C$ consists of cut vertices of $G$, thus $\{d\}\in\mathcal C(G)$.
Hence $|\nu_{\{d\}}(d)|\ge 2$.  From assumption $T\in\mathcal C(G)$, we have  $|\nu_{T}(u)|\ge 2$  for any $u\in T$.
	Therefore, if we can show that $|\nu_{T\cup \{d\}}(d)|\ge |\nu_{\{d\}}(d)|$ and $|\nu_{T\cup \{d\}}(v)|\ge |\nu_{T}(v)|$ for any $v\in T$, then the result follows.
	
	Let $U'=T\cup \{d\}$,  then $\{d\}, T\subseteq U'$.   Again using  Lemma \ref{lem:cutcomponents}, it suffices to show
	that  $N_G(d)\cap T=\emptyset$ and  $N_G(v)\cap \{d\}=\emptyset$.
		If $d=t_i$,  then $N_G(d)\subseteq C\cup\{s_1,t_r\}$. The two end vertices are leaves, so
\[
N_G(d)\cap T=N_{G[C]}(d)\cap C\cap T=N_{G[C]}(d)\cap M=\emptyset
\]
If $d\in\{a_i,b_i\}$, then $\{a_i,b_i\}\cap T=\emptyset$ and Lemma~\ref{lem:cuts}(1) yields $T\cap W_i=\emptyset$. For $d=a_i$,
	we have $N_G(d)=B_i\cup\{s_i\}$. If $s_i\in C$, then $d\in D$ excludes $s_i$ from $M$; otherwise $s_i$ is an end leaf. Thus
	$N_G(d)\cap T=\emptyset$. The case $d=b_i$ is symmetric.
\end{proof}

To establish the next lemma, we recall the notion of an admissible path, which is used to describe the reduced Gr\"{o}bner basis of a binomial edge ideal.

\begin{Definition}
	\label{admissiblepath}
	Let $G=(V(G),E(G))$ be a simple graph, and let $\alpha,\beta\in V(G)$ be two vertices with $\alpha<\beta$. A path $\pi$: $\alpha=u_0,u_1,\dots,u_k=\beta$ from $\alpha$ to $\beta$ is called admissible if
	\begin{enumerate}
		\item $u_i \neq u_j$, for $i \neq j$;
		\item for each $i\in [k-1]$, one has either  $u_i <\alpha$ or $u_i >\beta$;
		\item for any proper subset $\{u_{i_1}, u_{i_2}, \dots, u_{i_r}\}$ of $\{u_1, \dots, u_{k-1}\}$, the sequence $\alpha, u_{i_1}, \dots,$ $ u_{i_r}, \beta$ is not a path.
	\end{enumerate}
\end{Definition}

\begin{Lemma}\em{(\cite[Theorem 2.1]{HHHKR})}
	\label{Grobnerbase}
	Let $G$ be a simple graph and $S$ be equipped with the lexicographic order. Then the set
	\[
	\mathcal{G}\!=\!\bigcup_{\alpha<\beta}\!
	\big\{(\prod_{u_i >\beta} x_{u_i})(\prod_{u_j <\alpha} y_{u_j})f_{\alpha,\beta}\mid \alpha= u_0, u_1, \dots, u_k =\beta \text{ is an admissible path in } G \big\}
	\]
	gives a reduced Gröbner basis of $J_G$.
\end{Lemma}

\begin{Lemma}\label{lem:initial}
	Let $r$ be a positive integer and $G=F_{p_1}*\cdots*F_{p_r}$, where $p_i\ge 1$  for all $i\in [r]$.
For each $i\in[r]$ with $p_i\ge2$, set
	\[
	\begin{aligned}
		L_{a_i}&=\mathcal X(B_i)\cup\{x_{s_i}\},&
		L_{b_i}&=\mathcal X(A_i)\cup\{y_{t_i}\},\\
		R_{a_i}&=\bigl(\mathcal X(W_i)\setminus\{x_{b_i}\}\bigr)
		\cup\{x_{s_i}\},&
		R_{b_i}&=\bigl(\mathcal X(W_i)\setminus\{y_{a_i}\}\bigr)
		\cup\{y_{t_i}\}.
	\end{aligned}
	\]
For any vertex set $A$, write $\mathcal X(A)=\{x_w,y_w\mid w\in A\}$. For a set $L$ of variables, let $\deg_L(g)$ be the sum of the exponents of the variables in $L$ in the monomial $g$.  
	Suppose $g$ is   a monomial such that $g\notin \mathrm{in}_<(J_G)$. 
	\begin{enumerate}
		\item If for an $i \in [r]$, $p_i \geq 2$ and  $g\in \mathrm{in}_<(J_{G_{a_i}})$,
		then $\deg_{L_{a_i}}(g)\ge2$ and $\deg_{R_{a_i}}(g)\ge2$.
		\item If for an $i \in [r]$, $p_i \geq 2$ and  $g\in \mathrm{in}_<(J_{G_{b_i}})$,
		then $\deg_{L_{b_i}}(g)\ge2$ and $\deg_{R_{b_i}}(g)\ge2$.
		\item If  $N_G(c)=\{u,v\}$ with  $u<c<v$ and
		$g\in \mathrm{in}_<(J_{G_{c}})$, where $c=z_{j,2p_j}$  for some $j\in [r-1]$,
		then $x_u y_v\mid g$.
	\end{enumerate}
\end{Lemma}
\begin{proof}
		\noindent\textup{(1)}
Since $g\in\mathrm{in}_<(J_{G_{a_i}})$, Lemma~\ref{Grobnerbase} gives an admissible path $\pi$ in $G_{a_i}$ 
whose corresponding Gr\"obner basis element has a leading monomial $h$ dividing $g$. We have
	\begin{align}
		h=\left(\prod\limits_{\substack{w\in V(\pi)\\w<\alpha}}y_w\right)
		\left( \prod\limits_{\substack{w\in V(\pi)\\w>\beta}}x_w\right)x_\alpha y_\beta,
		\label{eq:my_equation1}
	\end{align}
	where $\alpha<\beta$, $\pi$ is an admissible path from $\alpha$  to $\beta$ in $G_{a_i}$  and $V(\pi)$ is the vertex set of $\pi$.
	For convenience, we shall denote  $	h$  as $h= \prod_{w\in V(\pi)}\xi_w$, where $ \xi_w\in\{x_w,y_w\}$.
	
	Since $g\notin  \mathrm{in}_<(J_{G})$, we have  $h\notin \mathrm{in}_<(J_G)$. Thus, there exists at least one edge  $\{u,v\}$  in $\pi$ that belongs to $E(G_{a_i})$  but not to $E(G)$. Therefore, $E(\pi)\setminus E(G)\neq \emptyset$.  Since $a_i=z_{i,2}\in V(F_{p_i})$,   the two endpoints $u$ and $v$ of edge $\{u,v\}$  belong to $V(F_{p_i})$  by Definition \ref{def:colon1}.
	
		Claim: $V(\pi)\subseteq V(F_{p_i})$.
	
Since $\pi$ is simple and uses a new edge in the $i$th block, leaving that block through $s_i$ or $t_i$ would put its endpoints on opposite
sides of that vertex. This contradicts condition (2) of  Definition~\ref{admissiblepath}. Thus $V(\pi)\subseteq V(F_{p_i})$.

	By the definition of $G_{a_i}$, we have   $u,v\in  B_i\cup\{s_i\}$. There are two cases: (i) If $u,v\in B_i$, then $\xi_u,\xi_v\in L_{a_i}$ and $\xi_u\xi_v\mid g$, since $\xi_u\xi_v\mid h$ and $h\mid g$. Thus,  $\deg_{L_{a_i}}(g)\ge2$.
	(ii) If $u=s_i$ and $v\in B_i$, then we claim that  $s_i=\alpha$. In fact, if $s_i$ is an internal vertex of $\pi$, then $N_{\pi}(s_i)\subseteq \{a_i\}\cup B_i$, contrary to condition (3) in Definition~\ref{admissiblepath}, since $G_{a_i}[\{a_i\}\cup B_i]$ is a complete graph. This also implies
	$\deg_{L_{a_i}}(g)\ge2$.

	Note that  $x_{b_i}\in L_{a_i}$ and  $R_{a_i}=\mathcal X(A_i)\cup (L_{a_i}\setminus\{x_{b_i}\})$. From the preceding argument, we know that $u,v\in B_i\cup\{s_i\}$ and
	$\xi_u\xi_v\mid h$. If neither $\xi_u$ nor $\xi_v$ is equal to $x_{b_i}$, then $\deg_{R_{a_i}}(g)\ge2$. We therefore consider the case in which $\xi_u=x_{b_i}$ or $\xi_v=x_{b_i}$.
	
Without loss of generality, assume that $\xi_u=x_{b_i}$. Thus $u=b_i$ and $b_i\ne\beta$ by \eqref{eq:my_equation1}.
	If $b_i=\alpha$, then $\beta=t_i$. Therefore, $\pi=\{b_i,t_i\}$, contrary to $E(\pi)\setminus E(G)\neq \emptyset$.
	Therefore, $b_i$ is not an endpoint of $\pi$.	Let $N_{\pi}(b_i)=\{w,v\}$. If $w\in B_i\cup\{s_i\}$, then $\{v,w\}\in E(G_{a_i})$.
Thus removing the vertex $b_i$ from $\pi$ leaves a path, contradicting condition (3) of Definition~\ref{admissiblepath}.
If $w=t_i$, then $\beta=t_i$ since $t_i$ is the largest vertex of the block and has degree one within it. This puts $b_i$ strictly
		between $\alpha$ and $\beta$, contrary to admissibility. Therefore $w\in A_i$. It follows that $\xi_w\in R_{a_i}$ and $\deg_{R_{a_i}}(g)\ge2$.
	
	\smallskip
Part (2) follows from (1) by reversing the chain and its vertex order and interchanging $x$ and $y$ in the leading monomial formula.

\smallskip
(3) If  $N_G(c)=\{u,v\}$ with  $u<c<v$, where $c=z_{j,2p_j}$  for some $j\in [r-1]$, then $u=z_{j, 2p_{j}-1}$ and $v=z_{j+1,2}$.
Thus, $\{u,v\}$ is the unique edge that belongs to $G_c$ but not to $G$.  Choose an admissible path $\pi$ in $G_c$ whose corresponding leading monomial divides $g$. The path uses the new edge $\{u,v\}$ and omits $c$, since the triangle $ucv$ would give a chord.
	In $G_c\setminus\{c\}$, the edge $\{u,v\}$ is the only connection between the two sides, with $u$ last on the left and $v$ first on
	the right. Thus $\alpha\le u<v\le\beta$, so admissibility forces $(\alpha,\beta)=(u,v)$ and $x_u y_v\mid g$.
\end{proof}

We now combine the initial-ideal estimates above with the cut-set description to obtain a lower bound for the $\mathrm{v}$-number.
\begin{Lemma}\label{lem:v_lower_bound}
	Let $r$ be a positive integer and $G=F_{p_1}*\cdots*F_{p_r}$, where $p_i\ge 1$ for all $i\in [r]$. Let $C=\{a_i,b_i\mid  p_i\ge2\}\cup \{t_i\mid i\in [r-1]\}$ be defined as in  Notation \ref{Notation1}.  Let $\lambda=|\{i:p_i\geq2\}|$ and $\mu=|\{i:p_i=1\}|$.
	If $|C|\ge1$, then
	\[
	\mathrm{v}(J_G)\ge 2\lambda+\left\lfloor\frac{2\mu}{3}\right\rfloor.
	\]
\end{Lemma}
\begin{proof}
	Since $r=\lambda+\mu$, we have $|C|=2\lambda+r-1=3\lambda+\mu-1$. Since
	\[
	\left\lceil\frac{2|C|}{3}\right\rceil
	=2\lambda+\left\lceil\frac{2\mu-2}{3}\right\rceil
	=2\lambda+\left\lfloor\frac{2\mu}{3}\right\rfloor,
	\]
	it suffices to prove $\mathrm{v}(J_G)\ge \left\lceil\frac{2|C|}{3}\right\rceil$.
	
	Let $f\in S$ be a $\mathbb{Z}^{|V(G)|}$-graded homogeneous polynomial such that $(J_G:f)=P_T(G)$ for some $T\in\mathcal C(G)$. By \cite[Proposition 3.3]{DJS}, we may assume that $\mathrm{in}_<(f)\notin\mathrm{in}_<(J_G)$. Let $g=\mathrm{in}_<(f)$, then $g\notin \mathrm{in}_<(J_{G})$ and $\deg(g)=\deg(f)$. Let $M=T\cap C$ and $D=C\setminus N_{G[C]}[M]$. We first prove the following two claims.

    	\noindent\textbf{Claim 1:} If $D\ne \emptyset$,  then   for any $d\in D$,  we have  $T\cup\{d\}\in\mathcal C(G)$ by Lemma \ref{lem:cuts1}, and
$f\in P_{T\cup\{d\}}(G)\subseteq P_T(G)+(x_d,y_d)$ by Lemmas  \ref{lem:huo}.
If $\deg_d(f)=0$, then 
	$f\in P_T(G)$, since $P_T(G)$ is a $\mathbb{Z}^{|V(G)|}$-graded homogeneous ideal.
This  contradicts the fact that $f\notin P_T(G)$. Thus $\deg_d(f) \geq 1$. Since $g = \operatorname{in}_<(f)$ has the same multidegree,
	\[
	\deg_{\mathcal{X}(\{d\})}(g) = \deg_d(f) \geq 1.
	\]

	\noindent\textbf{Claim 2:} If $M\ne \emptyset$, then  for any $w\in M$, we have  $w\in T$. Thus  $x_w\in P_T(G)=(J_G:f)$. Hence 
	$f\in(J_G:x_w)=J_{G_w}$, which implies $g\in  \mathrm{in}_<(J_{G_w})$.

	We define a set $\mathcal U_w$ as follows: 
	\[
	\mathcal U_w=
	\begin{cases}
		\{x_u,y_v\},
		& \text{ if $ w\in\Gamma$ and $N_G(w)=\{u,v\}$ with $u<w<v$},\\
		L_{a_i}, & \text{ if  $w=a_i$ and  $b_i\in M$},\\
		R_{a_i}, & \text{ if  $w=a_i$ and  $b_i\notin M$},\\
		L_{b_i}, &  \text{ if  $w=b_i$ and  $a_i\in M$},\\
		R_{b_i}, &  \text{ if  $w=b_i$ and  $a_i\notin M$}.
	\end{cases}
	\]
	Then it is easy to check
	\[
	\mathcal U_w\cap\mathcal X(C)
	\subseteq\mathcal X\bigl(N_{G[C]}[M]\bigr)
	\text{\ and \ } 
	\mathcal U_w\cap\mathcal X(D)=\emptyset.
	\]
	Furthermore,  for any different elements $w,w'$ in  $M$, we have  $\mathcal U_w\cap\mathcal U_{w'}=\emptyset$.
	On the other hand, since the  monomial $g\in  \mathrm{in}_<(J_{G_w})$ but $g\notin  \mathrm{in}_<(J_{G})$, 
	Lemma \ref{lem:initial} yields $\deg_{\mathcal U_w} (g)\ge 2$.
	
	We prove the lower bound by considering three cases.
	
	\noindent\textbf{Case 1}: If $D\ne\emptyset$ and $M\ne\emptyset$, we have  
	\[
	\deg (f)=\deg (g)\ge\sum_{w\in M}\deg_{\mathcal U_w}(g)+\sum_{d\in D}\deg_{\mathcal X(\{d\})}(g)\ge 2|M|+|D|.
	\]
	Since $D=C\setminus N_{G[C]}[M]$, we have 
	$|C|=|N_{G[C]}[M]|+|D|\le3|M|+|D|$.
	Thus
	\[
	\deg (f)\ge2|M|+|D|
	=\frac23\bigl(3|M|+|D|\bigr)+\frac13|D|
	\ge\frac{2|C|}{3}.
	\]
	
	\noindent\textbf{Case 2}: If $D=C\setminus N_{G[C]}[M]=\emptyset$, we have $C=N_{G[C]}[M]$. Since $|C|\ge1$, we have $M\ne \emptyset$ and $|C|=|N_{G[C]}[M]|\le3|M|$. Thus 
	\[
	\deg(f)=\deg(g)\ge 2|M|\ge \frac{2|C|}{3}.
	\]
	
	\noindent\textbf{Case 3}: If $M=\emptyset$, we have $D=C\setminus N_{G[C]}[M]=C$. Since $|C|\ge1$, we have $D\ne\emptyset$ and $|D|=|C|$. Thus 
	\[
	\deg(f)=\deg(g)\ge |D|=|C|\ge \frac{2|C|}{3}.
	\]

	Therefore,
	\[
	\mathrm{v}(J_G)\ge\left\lceil\frac{2|C|}{3}\right\rceil. \qquad\qedhere
	\]
\end{proof}
We now prove an explicit formula for the v-number of Cohen-Macaulay binomial edge ideals of bipartite graphs obtained by taking gluing several copies of $F_{p_i}$ using the $*$ operation. We, in fact, show that the lower bound in Lemma~\ref{lem:v_lower_bound} is an equality.
\begin{Theorem}\label{thm:main1}
	Let $r$ be a positive integer and $G=F_{p_1}*\cdots*F_{p_r}$, where $p_i\ge 1$  for all $i\in [r]$.
	Let $\lambda=|\{i:p_i\geq2\}|$ and $\mu=|\{i:p_i=1\}|$. Then
	\[
	\mathrm{v}(J_G)=2\lambda+\left\lfloor\frac{2\mu}{3}\right\rfloor,
	\]
	In particular, if every $p_i\geq2$, then $\mathrm{v}(J_G)=2r$.
\end{Theorem}

\begin{proof}
	Let $C=\{a_i,b_i\mid  p_i\ge2\}\cup \{t_i\mid i\in [r-1]\}$ be defined as in  Notation 	\ref{Notation1}.  Then   $|C|=2\lambda+r-1=3\lambda+\mu-1$, since $r=\lambda+\mu$.	Since
\[
\left\lceil\frac{2|C|}{3}\right\rceil
=2\lambda+\left\lceil\frac{2\mu-2}{3}\right\rceil
=2\lambda+\left\lfloor\frac{2\mu}{3}\right\rfloor,
\]
it suffices to prove $\mathrm{v}(J_G)=\left\lceil\frac{2|C|}{3}\right\rceil$.	If $|C|=0$, then $r=1$ and $G=F_{p_1}=K_2$ is  a complete graph on two vertices. Thus  $\mathrm{v}(J_G)=0$ by Remark
\ref{complete}.

Henceforth, assume that $|C|\ge1$. By  Lemma \ref{lem:v_lower_bound}, we deduce
$\mathrm{v}(J_G)\ge \left\lceil\frac{2|C|}{3}\right\rceil$. It suffices to prove that $\mathrm{v}(J_G)\le \left\lceil\frac{2|C|}{3}\right\rceil$.

	For any $\emptyset\ne U\in \calC(G)$, we have $U\cap C\ne \emptyset$. In fact, if $U\cap C=\emptyset$, we have $a_i,b_i\notin U$ with $p_i\ge2$. By Lemma \ref{lem:cuts}, we have $U\cap W_i=\emptyset$ with $p_i\ge2$. Therefore 
\[
U=\left(\bigcup_{i:\,p_i\ge2}(U\cap W_i)\right)\cup(U\cap C)\cup(U\cap\{s_1,t_r\})=\emptyset.
\]
This contradicts $U\ne\emptyset$.
If $1\le |C|\le 2$, then we  choose $h=\prod\limits_{i\in C}x_i$. Thus    for each $\emptyset\ne U\in \mathcal{C}(G)$,  we have $h\in P_U(G)$,  which implies that $\bigcap\limits_{\substack{U\in\mathcal C(G)\\U\ne \emptyset}}(P_U(G):h)=S$. It follows that
\[
(J_G:h)=(\bigcap_{U\in\mathcal C(G)}P_U(G):h)
=(P_{\emptyset}(G):h)\cap  [\bigcap_{\substack{U\in\mathcal C(G)\\U\ne \emptyset}}(P_U(G):h)]
=P_{\emptyset}(G),
\]
where the last equality holds because of $h\notin P_{\emptyset}(G)$.
It follows that
\[
\mathrm{v}(J_G)\le \mathrm{v}_{\emptyset}(J_G)\le \deg(h)=|C|=\left\lceil\frac{2|C|}{3}\right\rceil.
\]
Now suppose $|C|\ge3$.  We  rewrite $C$ as $C=\{c_1,\ldots,c_N\}$ where  $c_1<c_2<\cdots<c_N$
and 	$N=3k+\varepsilon$ with $\varepsilon\in\{0,1,2\}$.  We decompose $C$ into  maximal blocks
\[
C= C_1 \cup \cdots \cup C_k\cup C_{k+1},
\]
where $C_i=\{c_{3i-2},c_{3i-1},c_{3i}\}$ for each $i\in [k]$ and $C_{k+1}=\begin{cases}
	\emptyset,
	& \text{ if $ \varepsilon=0$},\\
	\{c_{3k+1} \}, & \text{ if  $ \varepsilon=1$},\\
	\{c_{3k+1}, c_{3k+2}\}, & \text{ if  $ \varepsilon=2$}.
\end{cases}$\\
Set $S_0=\{c_{3i-1}\mid i\in [k] \}$. Then $|S_0|=k\ge 1$ and $|C_{k+1}|=\varepsilon$.
For each  $c\in S_0$, we define $q_c=f_{u_cv_c}$, where
\begin{align*}
	(u_c,v_c)&=
	\begin{cases}
		(z_{i,2p_i-3},b_i), & \text{ if $c=a_i$,}\\
		(a_i,z_{i,4}), &\text{ if  $c=b_i$,}\\
		(u,v), &\text{ if $c=t_i$ and  $N_G(c)=\{u,v\}$ with  $u<v$.}
	\end{cases}
\end{align*}
By the definition of $F_{p_i}$ and the chain gluing, we have
\[
N_G(u_c)\cap N_G(v_c)=
\begin{cases}
	A_i, &  \text{ if $c=a_i$,}\\
	B_i, &  \text{ if $c=b_i$,}\\
	\{t_i\}, &  \text{ if $c=t_i$.}
\end{cases}
\]
Let $K_c=N_G(u_c)\cap N_G(v_c)$,  $T_0=\bigsqcup_{c\in S_0}K_c$  and
\begin{align}
	h=\left(\prod_{i\in C_{k+1}}x_i\right)
	\left(\prod_{c\in S_0}q_c\right),
	\label{eq:my_equation2}
\end{align}
where  $\prod\limits_{i\in C_{k+1}}x_i=1$ if $C_{k+1}=\emptyset$.  Then, by the choice of $T_0$ and $S_0$,  we have $T_0\cap C=S_0 $, $u_c,v_c\notin T_0$, and
\[
\deg (h)=|C_{k+1}|+2|S_0|=2k+\varepsilon=\left\lceil\frac{2|C|}{3}\right\rceil.
\]

\noindent\textbf{Claim 1:}   $T_0\in \calC(G)$ and $h\notin P_{T_0}(G)$.  Thus $(P_{T_0}(G):h)=P_{T_0}(G)$.

By the block structure, $G\setminus K_c$ separates $u_c$ and $v_c$. 	For $c=a_i$ and $p_i\ge3$, we have $N_G(u_c)=K_c$, and the
	case $c=b_i$ is symmetric. For $p_i=2$ the block is a four-vertex	path, and for $c=t_i$ the two neighbors lie on opposite sides
	of the gluing vertex.	Since $u_c,v_c\notin T_0$, they remain separated in $G\setminus T_0$. Thus every $w\in K_c$ satisfies $|\nu_{T_0}(w)|\ge2$, 
	and Lemma~\ref{lem:cutcomponents} gives $T_0\in\mathcal C(G)$. 	Also $q_c\notin P_{T_0}(G)$ for every $c\in S_0$, and
	$x_i\notin P_{T_0}(G)$ for $i\in C_{k+1}$. Primality gives $h\notin P_{T_0}(G)$.

\noindent\textbf{Claim 2:}  For any $U\in\mathcal{C}(G)$ such that $U\ne T_0$,  we have $h\in P_U(G)$. Thus
\[
(J_G:h)=(\bigcap_{U\in\mathcal C(G)}P_U(G):h)
=(P_{T_0}(G):h)\cap  [\bigcap_{\substack{U\in\mathcal C(G)\\U\neq   T_0}}(P_U(G):h)]
=P_{T_0}(G).
\]
This implies that $\mathrm{v}(J_G)\le \mathrm{v}_{T_0}(J_G)\le \deg(h)=\left\lceil\frac{2|C|}{3}\right\rceil$.

\medskip
\emph{Proof of Claim 2.}
Let $U\in\mathcal{C}(G)$  such that $U\ne T_0$. Then $U\cap\{ z_{1,1},z_{r,2p_r}\}=\emptyset$ and for any vertex $v\in V(G)\setminus \{z_{1,1},z_{r,2p_r}\}$, we have  $v\in C\cup\bigcup_{p_i\ge2}W_i$. Thus
\begin{align}
	U=U\cap V(G)=U\cap [\{z_{1,1},z_{r,2p_r}\}\cup C\cup\bigcup_{p_i\ge2}W_i]=(U\cap  C)\cup\bigcup_{p_i\ge2}(U\cap W_i).
	\label{eq:my_equation3}
\end{align}
We consider two cases:

	\noindent\textbf{Case 1}: If $T_0\not\subseteq U$, then there exists some $c\in S_0$ such that $K_c\not\subseteq U$, since $T_0=\bigcup_{c\in S_0}K_c$. We choose $w\in K_c\setminus U$. Thus $w\in N_G(u_c)\cap N_G(v_c)$, so $\{u_c,w\},\{w,v_c\}\in E(G)$.
If $u_c\in U$ or $v_c\in U$, then $q_c\in P_U(G)$. Otherwise, $u_c$ and $v_c$ belong to the same connected component
of $G\setminus U$, thus $q_c\in P_U(G)$. By \eqref{eq:my_equation2}, we obtain $h\in P_U(G)$.

\medskip
\noindent\textbf{Case 2}: If $T_0\subsetneq U$, then $S_0\subseteq U$ since  $T_0\cap C=S_0$. To prove $h\in P_U(G)$, we only need to prove $U\cap C_{k+1}\ne\emptyset$. Suppose, to the contrary, that $U\cap C_{k+1}=\emptyset$.
We will show that this forces $T_0=U$, a contradiction.

By \eqref{eq:my_equation3}, we need to compute $U\cap  C$ and $U\cap W_i$ for all $p_i\ge 2$.

First, we determine $U \cap C$. Since $C = S_0 \sqcup N_{G[C]}(S_0) \sqcup C_{k+1}$, we have
\begin{align}
	U\cap C=(U\cap S_0)\sqcup (U\cap N_{G[C]}(S_0))\sqcup (U\cap C_{k+1})= S_0\sqcup (U\cap N_{G[C]}(S_0)).
	\label{eq:my_equation4}
\end{align}
Now we compute $U\cap N_{G[C]}(S_0)$. Let $c\in S_0$, then there are three subcases:
\begin{itemize}
	\item[(i)] If $c\in\Gamma$, then $N_{G[C]}(c)=\{u_{c},v_{c}\}$. Since $c\in U$ and $U \in \mathcal{C}(G)$, Lemma \ref{lem:cutcomponents} implies $|\nu_{U}(c)|\ge2$. Since $|N_G(c)|=2$, it follows that $N_{G}(c)\cap U=\emptyset$. Thus $N_{G[C]}(c)\cap U=\emptyset$.
	\item[(ii)] If $c=a_i$, then $A_i=K_c\subseteq T_0\subseteq U$. By Lemma~\ref{lem:cuts}(2), this implies $U\cap B_i=\emptyset$, so in particular $b_i\notin U$. Moreover, $s_i\notin U$: indeed, $N_G(s_i)$ consists of $a_i$ and at most one other vertex. Since $a_i\in U$, if $s_i$ also belonged to $U$, it would have at most one neighbor outside $U$, contrary to Lemma~\ref{lem:cutcomponents}. Thus $N_{G[C]}(a_i)=\{s_i,b_i\}\cap C$ is disjoint from $U$.
	\item[(iii)] If $c=b_i$, then similarly $B_i=K_c\subseteq U$, and Lemma~\ref{lem:cuts}(2) gives $U\cap A_i=\emptyset$, so $a_i\notin U$. Also, $t_i\notin U$: the vertex $t_i$ has $b_i$ and at most one other neighbor, and $b_i\in U$; hence $t_i\in U$ would contradict Lemma~\ref{lem:cutcomponents}. Therefore $N_{G[C]}(b_i)=\{a_i,t_i\}\cap C$ is disjoint from $U$.
\end{itemize}
Hence, $U\cap N_{G[C]}(S_{0})=\emptyset$.  By \eqref{eq:my_equation4}, we obtain $U\cap C=S_{0}=T_{0}\cap C$.
	
	Now, for any $p_i\ge2$, we compute $U\cap W_i$. There are three cases:
	\begin{itemize}
		\item[(i)] If $a_{i}\in S_{0}$, then $A_{i}=N_{G}(u_{a_{i}})\cap N_{G}(v_{a_{i}})=K_{a_{i}}\subseteq T_{0}\subseteq U$.
		\item[(ii)] If $b_{i}\in S_{0}$, then similarly, $B_{i}=N_{G}(u_{b_{i}})\cap N_{G}(v_{b_{i}})=K_{b_{i}}\subseteq T_{0}\subseteq U$.
		\item[(iii)] If $a_{i},b_{i}\notin S_{0}$, then since $a_i, b_i \in C \setminus S_0$ and $U \cap C = S_0$, it follows that $\{a_i, b_i\} \cap U = \emptyset$.
	\end{itemize}
	Hence,	by  (1) and (2) of  Lemma \ref{lem:cuts}, we have
	\[
	U\cap W_i=
	\begin{cases}
		A_i, & \text{ if $a_i\in S_0$,}\\
		B_i, & \text{ if  $b_i\in S_0$,}\\
		\emptyset, & \text{ if $a_i,b_i\notin S_0$. }
	\end{cases}
	\]
	Note that by the definition of $T_0 = \bigsqcup_{c \in S_0} K_c$, we also have $T_0 \cap W_i = A_i$ if $a_i \in S_0$, $T_0 \cap W_i = B_i$ if $b_i \in S_0$, and $T_0 \cap W_i = \emptyset$ if $a_i, b_i \notin S_0$. Thus, $U \cap W_i = T_0 \cap W_i$ for all $p_i \ge 2$.
	Therefore,  by \eqref{eq:my_equation3},
	\[
	U=(U\cap C)\cup\bigcup_{p_i\ge2}(U\cap W_i)=(T_0\cap C)\cup\bigcup_{p_i\ge2}(T_0\cap W_i)=T_0,
	\]
	which yields a contradiction to $T_{0}\subsetneq U$. Consequently, we must have $U\cap C_{k+1}\ne\emptyset$. By the expression of $h$, we conclude that $h\in P_{U}(G)$.
\end{proof}

Taking $r=1$ in Theorem~\ref{thm:main1} gives the value for a single building block $F_p$.
\begin{Corollary}\label{cor:vnumber-Fp}
	Let $G=F_p$ where $p\ge 1$. Then
	\[
	\mathrm{v}(J_G)=\begin{cases}
		0,& \text{ if $p=1$},\\
		2, & \text{  if $p\ge 2$}.
	\end{cases}
	\]
\end{Corollary}

The path case is an immediate specialization of Theorem~\ref{thm:main1}; in particular, it recovers \cite[Corollary 3.6]{DJS}.
\begin{Corollary}\label{path}
Let $G=P_n$ be a path on $n\ge2$ vertices. Then $\mathrm{v}(J_G)=\left\lceil\frac{2(n-2)}{3}\right\rceil$.
\end{Corollary}
\begin{proof} Note that $G$ can be regarded as $G=F_{p_1}*\cdots*F_{p_{n-1}}$, where $p_i=1$  for all $i\in [n-1]$.
	By Theorem~\ref{thm:main1}, we obtain
	\[
	\mathrm{v}(J_G)=
	\left\lfloor\frac{2(n-1)}{3}\right\rfloor=\left\lceil\frac{2(n-2)}{3}\right\rceil    \quad\quad  \qedhere
	\]	
\end{proof}
We next turn to the $\circ$-construction. Unlike the $*$-case, the proof of its exact formula uses the support of a polynomial $f$ satisfying $(J_G:f)=P_T(G)$. We first fix notation for the iterated $\circ$-construction.

We next turn to the $\circ$-construction. Unlike the $*$-case, the proof of its exact formula uses the support of a polynomial $f$ satisfying $(J_G:f)=P_T(G)$. We first fix notation for the iterated $\circ$-construction.

\begin{Notation}\label{not:fp-circle}
	Let $r$ and $p_i$ be positive integers such that  $p_i\ge3$ for each
	$i\in [r] $, and let
	$G=F_{p_1}\circ\cdots\circ F_{p_r}$.
	For each $i\in[r]$, let the vertex set and  the edge set  of $F_{p_i}$ be
	\[
	V(F_{p_i})=\{z_{i,1},\ldots,z_{i,2p_i}\},
	\]
	and
	\[
	E(F_{p_i})
	=
	\bigl\{
	\{z_{i,2j},z_{i,2k-1}\}: 1\le j\le p_i \text{ and } j\le k\le p_i
	\bigr\},
	\]
	respectively.
	For each $1\le i<r$, the $\circ$ operation deletes
	$z_{i,2p_i}$ and $z_{i+1,1}$ and identifies
	$z_{i,2p_i-1}$ with $z_{i+1,2}$.
	For each $i\in[r]$, let
	$R_i=\{z_{i,j}:2\le j\le2p_i-1\}$, $h_i=z_{i,2p_i-1}$ and $h_0=z_{1,2}$.
	Then in $G$, $R_i\cap R_{i+1}=\{h_i\}$.
\end{Notation}

The following lemma describes the restrictions imposed by the cut set $T$ on the vertex support of $f$. It will be the key ingredient in the proof of the exact formula below.
\begin{Lemma}\label{lem:circle-separator-support}
	Let $G$ be a finite simple graph with the vertex set $V(G)$. Let $T\in\mathcal C(G)$ and suppose that $f\in S$ is a $\mathbb{Z}^{|V(G)|}$-graded homogeneous polynomial such that $(J_G:f)=P_T(G)$. Set $W=\{v\in V(G)\mid \deg_v(f)>0\}$. Then the following statements hold.
	\begin{itemize}
		\item [(i)] $W\cap T=\emptyset$.
		\item[(ii)] Let $H$ be a connected component of $G\setminus T$. If $W\cap V(H)\ne\emptyset$, then $W\cap V(H)$ is a connected dominating set of $H$. Otherwise, $H$ is a complete graph.
		\item[(iii)] If $T\ne\emptyset$, then for each $t\in T$, there exist two distinct connected components $G_1,G_2$ of $G\setminus T$ such that
		\[
		N_G(t)\cap W\cap V(G_j)\ne\emptyset\quad\text{for }j=1,2.
		\]
	\end{itemize}
\end{Lemma}
\begin{proof}
	(i) For each $t\in T$, we have $(x_t,y_t)\subseteq P_T(G)$. Since $f\notin P_T(G)$ by Lemma \ref{lem:huo}, it follows that $f\notin(x_t,y_t)$. On the other hand, if $\deg_t(f)>0$, then every monomial of $f$ is divisible by either $x_t$ or $y_t$, which would imply $f\in(x_t,y_t)$. Thus $\deg_t(f)=0$ for every $t\in T$, and consequently $W\cap T=\emptyset$.
	
	We first establish an observation that will be used in the remainder of the proof. Write $V=V(G)$ and, for distinct $a,b\in V$, set $f_{ab}=x_ay_b-x_by_a$, as defined earlier. Let $A=\KK[x_w,y_w\mid w\in W]$. By the definition of $W$ and Lemma \ref{lem:huo}, we have $f\in A\setminus P_T(G)$.
	
		For any $U\subseteq V\setminus W$, let $H_1,\ldots,H_q$ be the connected components of $G\setminus U$. Since
	\[
	P_U(G)= (x_i, y_i : i\in U) + J_{\widetilde{H_{1}}} + \cdots + J_{\widetilde{H_{q}}},
	\]
where $\widetilde{H_i}$ is the complete graph on $V(H_i)$, setting all variables indexed outside $W$ to zero yields
	\[
	P_U(G)\cap A=
	\bigl(f_{ab}\mid a,b\in W\cap V(H_j),\text{\ for some\ } j\in [q],\ a\ne b\bigr)_{A}.
	\]
	If $T\subseteq U$, then each $H_j$ is contained in a connected component of $G\setminus T$, and hence
	\[
	P_U(G)\cap A\subseteq P_T(G)\cap A.
	\]
	Consequently, $f\notin P_U(G)$. Since $P_U(G)$ is prime, $(P_U(G):f)=P_U(G)$, and therefore
	\begin{align}
		P_T(G)=(J_G:f)\subseteq(P_U(G):f)=P_U(G).
		\label{eq:my_equation5}
	\end{align}
	
		\medskip
	(ii) Let $H$ be a connected component of $G\setminus T$. First suppose that $W\cap V(H)\ne\emptyset$.
	
	We first show that $G[W\cap V(H)]$ is connected. The assertion is clear if $|W\cap V(H)|=1$. Otherwise, set $U=V\setminus W$. For any distinct $a,b\in W\cap V(H)$, we have
	\[
	f_{ab}\in P_T(G)\subseteq P_U(G)
	\]
	by (\ref{eq:my_equation5}). Hence $a$ and $b$ belong to the same connected component of $G\setminus U=G[W]$. Since $W\cap T=\emptyset$ and $H$ is a connected component of $G\setminus T$,  every path in $G[W]$ connecting $a$ and $b$ is contained in $G[W\cap V(H)]$. This proves the claim.
	
		Next, we show that $W\cap V(H)$ dominates $H$. Let $z\in V(H)\setminus W$ and choose $w\in W\cap V(H)$. Set $U=V\setminus(W\cup\{z\})$. By (i), $T\subseteq U$, so (\ref{eq:my_equation5}) yields
	\[
	f_{zw}\in P_T(G)\subseteq P_U(G).
	\]
	Thus $z$ and $w$ belong to the same connected component of $G\setminus U=G[W\cup\{z\}]$.  A path connecting them in this graph is contained in $H$, and its first vertex after $z$ belongs to $W\cap V(H)$. Therefore,
	\[
	N_G(z)\cap(W\cap V(H))\ne\emptyset.
	\]
	Together with the connectivity proved above, this shows that $W\cap V(H)$ is a connected dominating set of $H$.
	
	Now suppose that $W\cap V(H)=\emptyset$. If $|V(H)|=1$, then $H$ is complete. Otherwise, let $a,b\in V(H)$ be any two distinct vertices and set $U=V\setminus(W\cup\{a,b\})$. Again, $T\subseteq U$ by (i), and (\ref{eq:my_equation5}) gives
	\[
	f_{ab}\in P_T(G)\subseteq P_U(G).
	\]
	Hence $a$ and $b$ belong to the same connected component of $G\setminus U=G[W\cup\{a,b\}]$. Since $W\cap V(H)=W\cap T=\emptyset$ and $H$ is a connected component of $G\setminus T$, there are no edges between $\{a,b\}$ and $W$. Thus
	\[
	G[W\cup\{a,b\}]=G[W]\sqcup G[\{a,b\}].
	\]
Hence $a$ and $b$ are adjacent. Since $a,b$ were arbitrary, $H$ is complete.
	
		\medskip
	(iii) Fix $t\in T$. Since $(J_G:f)=P_T(G)$, we have $x_tf\in J_G$. Set $U=V\setminus(W\cup\{t\})$. Then $J_G\subseteq P_U(G)$ and $x_t\notin P_U(G)$. By the primality of $P_U(G)$, it follows that $f\in P_U(G)$. Since $f\in A\setminus P_T(G)$, we obtain
	\[
	f\in\bigl(P_U(G)\cap A\bigr)\setminus
	\bigl(P_T(G)\cap A\bigr).
	\]
	In particular,
	\[
	P_U(G)\cap A\not\subseteq P_T(G)\cap A.
	\]
Let $H_1,\ldots,H_q$ be the connected components of $G\setminus U=G[W\cup\{t\}]$. By the description of $P_U(G)\cap A$ above, we have
	\[
	P_U(G)\cap A=
	\bigl(f_{ab}\mid a,b\in W\cap V(H_j),\text{\ for some\ } 1\le j\le q,\ a\ne b\bigr)_{A},
	\]
This non-containment implies that at least one of these generators does not belong to $P_T(G)$; otherwise, all generators would belong to $P_T(G)\cap A$. Thus there exist distinct $a,b\in W$ belonging to the same connected component of $G\setminus U$ such that $f_{ab}\notin P_T(G)$. Consequently, $a$ and $b$ belong to distinct connected components of $G\setminus T$.  Without loss of generality, assume that $a\in V(G_1)$ and $b\in V(G_2)$, where $G_1$ and $G_2$ are distinct connected components of $G\setminus T$.
	
		Since $a$ and $b$ belong to the same connected component of $G[W\cup\{t\}]$, there exists a simple path
	\[
	\pi:\quad a=v_0,v_1,\ldots,v_m=b
	\]
	in $G[W\cup\{t\}]$. This path must pass through $t$, since otherwise it would connect two distinct connected components of $G\setminus T$. Let $v_s=t$, where $s\in [m-1]$. Since $\pi$ is simple and $t$ is its only vertex in $T$, the vertices $v_0,\ldots,v_{s-1}$ all belong to $G_1$, while $v_{s+1},\ldots,v_m$ all belong to $G_2$.  In particular,
	\[
	v_{s-1}\in N_G(t)\cap W\cap V(G_1)
	\quad\text{and}\quad
	v_{s+1}\in N_G(t)\cap W\cap V(G_2).
	\]
	This completes the proof of (iii).
	\end{proof}

We now establish the exact formula for the $\mathrm{v}$-number of the $\circ$-construction.
\begin{Theorem}\label{thm:fp-circle-vnumber-ge3}
	Let $r$ and $p_i$ be positive integers such that $p_i\ge3$ for each
	$i\in [r]$, and let
	$G=F_{p_1}\circ\cdots\circ F_{p_r}$.
	Then
	\[
	\mathrm{v}(J_G)=r+1.
	\]
\end{Theorem}
\begin{proof}
By Notation~\ref{not:fp-circle}, $\{h_0,\ldots,h_r\}$ is a connected
		dominating set. By \cite[Theorem 3.2]{JS},
		\[
		\mathrm v(J_G)\le\mathrm v_\emptyset(J_G)=\gamma_c(G)\le r+1.
		\]
	It remains to prove the reverse inequality.
	
Choose $T\in\mathcal C(G)$ with	$\mathrm v_T(J_G)=\mathrm v(J_G)$. By Lemma~\ref{lem:huo},
		there is a $\mathbb Z^{|V(G)|}$-homogeneous polynomial $f\in S$ with
		$(J_G:f)=P_T(G)$ and $\deg(f)=\mathrm v(J_G)$.  Let
	$W=\{v\in V(G):\deg_v(f)>0\}$.	It is enough to show that $|W|\ge r+1$, since then $\deg(f)\ge |W|\ge r+1$ and consequently $\mathrm{v}(J_G)\ge r+1$.

	Set
\[
\mathcal E=\big\{i\in[r]:p_i=3
\text{ and }T\cap R_i=\{h_{i-1},h_i\}\big\},
\]
where $R_i$ is defined as in Notation \ref{not:fp-circle}, and	$\mathcal O=[r]\setminus\mathcal E$.

\medskip
\noindent\textbf{Claim 1:} For each $i\in\mathcal O$, we have	$|W\cap R_i|\ge2$.

Fix $i\in\mathcal O$.	If	$T\cap(R_i\setminus\{h_{i-1},h_i\})\ne\emptyset$,  then we 	choose	$t\in T\cap(R_i\setminus\{h_{i-1},h_i\})$.
Since $N_G(t)\subseteq R_i$, Lemma	\ref{lem:circle-separator-support} (iii) yields
\[
|W\cap R_i|\ge |N_G(t)\cap W|\ge2.
\]
We may therefore assume that	$T\cap R_i\subseteq\{h_{i-1},h_i\}$.	We distinguish three cases:

	(1) If $T\cap R_i=\emptyset$, then let $H$ be the component of	$G\setminus T$ containing $R_i$. Then $H$ is not complete.
By Lemma \ref{lem:circle-separator-support} (ii),	$W\cap V(H)$ is a nonempty connected dominating set of $H$.	 Write $D=W\cap V(H)$ and note that  $N_G[z_{i,3}]\cup N_G[z_{i,4}]\subseteq R_i$. Thus $D\cap R_i$	is nonempty, and a lone boundary vertex misses $z_{i,3}$ or
	$z_{i,4}$ on its own bipartition side. A lone	interior vertex forces $|D|=1$ by connectivity and also misses	another vertex on its side. Thus $|D\cap R_i|\ge2$.

		(2) If $T\cap R_i=\{h_{i-1},h_i\}$, then $G[R_i\setminus\{h_{i-1},h_i\}]$ is a connected component of $G\setminus T$, which we denote by $H$.
Thus $H$ is isomorphic to $F_{p_i-2}$.	Since $i\in\mathcal O$, we have $p_i\ge4$. Hence $H$ is not complete.
By Lemma \ref{lem:circle-separator-support} (ii), $W\cap V(H)$ is a nonempty connected dominating set of $H$.
It follows that
\[
|W\cap R_i|=|W\cap V(H)|\ge2.
\]

(3) Suppose that $|T\cap R_i|=1$.  By reversing the order of the chain and the vertex labels within each block, we may assume that $T\cap R_i=\{h_{i-1}\}$. Let $H$ be the component of $G\setminus T$ containing $R_i\setminus\{h_{i-1}\}$. Then $H$ is not complete. By Lemma \ref{lem:circle-separator-support} (ii), $W\cap V(H)$ is a nonempty connected  dominating set of $H$. Let $D=W\cap V(H)$ and suppose $|D\cap R_i|\le1$.  Since $N_H[z_{i,3}]=\{z_{i,3},z_{i,4}\}$, the unique vertex in $D\cap R_i$ must be one of these two vertices. As $h_i\notin D$, 
	the connectivity of $D$ \(D\) forces $D\subseteq R_i$. The vertices $z_{i,3}$  and $h_i$ are nonadjacent, whereas, when $p_i\ge4$, the vertices$z_{i,4}$ and $z_{i,6}$) are nonadjacent. Therefore, we must have $p_i=3$ and $D=\{z_{i,4}\}$.

If $i=r$, then $z_{r,2p_r}\in V(H)$. However, $z_{r,2p_r}\notin N_G[z_{r,4}]$, contradicting
the fact that $W\cap V(H)$ dominates $H$.

Now suppose that $i<r$. Consider the vertex $z_{i+1,3}$, for which
\[
N_G(z_{i+1,3})=\{h_i,z_{i+1,4}\}.
\]
We distinguish two subcases:
\begin{itemize}
	\item[(i)] If $z_{i+1,3}\notin T$, then $z_{i+1,3}\in V(H)$. Since $z_{i+1,3}\notin N_G[z_{i,4}]$,	the set $W\cap V(H)$ does not dominate $H$,
	a contradiction.
	
	\item[(ii)] If $z_{i+1,3}\in T$, then Lemma	\ref{lem:circle-separator-support} (iii) implies that $h_i\in W$, contradicting	$W\cap V(H)=\{z_{i,4}\}$.
\end{itemize}
This completes the proof of Claim 1.

	\medskip
\noindent\textbf{Claim 2:} $|W|\ge r+1$.

Let $a=|\mathcal O|$. If $a=0$, then $p_i=3$ for all $i\in[r]$, and $T=\{h_0,\ldots,h_r\}$.
Thus
\[
N_G(h_0)\setminus T=\{z_{1,1},z_{1,3}\},\quad
N_G(h_r)\setminus T=\{z_{r,4},z_{r,2p_r}\},
\]
and
\[
N_G(h_i)\setminus T
=\{z_{i,4},z_{i+1,3}\}
\text{ for }i\in[r-1].
\]
By Lemma \ref{lem:circle-separator-support} (i) and (iii), we obtain
\[
\{z_{1,1},z_{r,2p_r}\}\cup
\bigcup_{i=1}^r\{z_{i,3},z_{i,4}\}
\subseteq W.
\]
Since these $2r+2$ vertices are pairwise distinct, we have $|W|\ge2r+2\ge r+1$.

Suppose now that $a>0$.  Write   $\mathcal O=\bigsqcup_{j=1}^{s}\mathcal O_j$, where $s\ge1$ and $\mathcal O_j=\{\ell_j,\ell_j+1,\ldots,\ell_j+k_j\}$
with $k_j\ge0$ for each $j\in [s]$, and $\ell_j+k_j+1<\ell_{j+1}$ for each $j\in [s-1]$.
By Claim 1, we obtain
\[
\left|W\cap\bigcup_{i\in\mathcal O}R_i\right|=\sum_{i\in\mathcal O}|W\cap R_i|-\sum_{\substack{i\in [r-1]\\i,i+1\in\mathcal O}}|W\cap\{h_i\}|
\ge 2a-(a-s)=a+s.
\]
If $a=r$, then $s=1$, and the desired inequality follows. Thus, we may assume that $0<a<r$.

Write  $[r]=\mathcal E_0\sqcup\mathcal O_1\sqcup\mathcal E_1\sqcup\cdots\sqcup\mathcal O_s\sqcup\mathcal E_s$,
where
\[
\mathcal E_0=\{i\in[r]:i<\ell_1\},\qquad
\mathcal E_s=\{i\in[r]:i>\ell_s+k_s\},
\]
and
\[
\mathcal E_j=
\{i\in[r]:\ell_j+k_j<i<\ell_{j+1}\},
\qquad j\in[s-1].
\]
Then $\mathcal E=\bigsqcup_{j=0}^{s}\mathcal E_j$. Moreover, $\mathcal E_j\ne\emptyset$ for each $j\in[s-1]$,
whereas $\mathcal E_0$ and $\mathcal E_s$ may be empty.

First fix $j\in[s-1]$ and consider $\mathcal E_j$.  If $|\mathcal E_j|\ge2$,   then we choose consecutive indices $\ell,\ell+1\in\mathcal E_j$.
Thus $h_\ell\in T$ and $N_G(h_\ell)\setminus T=\{z_{\ell,4},z_{\ell+1,3}\}$.
By Lemma \ref{lem:circle-separator-support} (i) and (iii), we obtain $\{z_{\ell,4},z_{\ell+1,3}\}\subseteq W$.
Applying the same argument to each pair of consecutive indices in $\mathcal E_j$, we get
\[
\left|W\cap\bigcup_{i\in\mathcal E_j}R_i\right|
\ge2(|\mathcal E_j|-1)
\ge|\mathcal E_j|-1.
\]
If $|\mathcal E_j|=1$, the last inequality is immediate. Therefore, in either case,
\[
\left|W\cap\bigcup_{i\in\mathcal E_j}R_i\right|
\ge|\mathcal E_j|-1.
\]
Next, consider $\mathcal E_0$. If $\mathcal E_0\ne\emptyset$, then $h_0\in T$ and $N_G(h_0)\setminus T=\{z_{1,1},z_{1,3}\}$.
Again, by Lemma \ref{lem:circle-separator-support} (i) and (iii), we have $\{z_{1,1},z_{1,3}\}\subseteq W$.
Combining this with the preceding argument for consecutive indices, we obtain
\[
\left|W\cap\left(\{z_{1,1}\}\cup
\bigcup_{i\in\mathcal E_0}R_i\right)\right|
\ge2(|\mathcal E_0|-1)+2
\ge|\mathcal E_0|.
\]
Similarly, we have
\[
\left|W\cap\left(\{z_{r,2p_r}\}\cup
\bigcup_{i\in\mathcal E_s}R_i\right)\right|
\ge2(|\mathcal E_s|-1)+2
\ge|\mathcal E_s|.
\]
Any boundary vertex shared with an exceptional block lies in $T$. Since $W\cap T=\emptyset$, the sets counted above are disjoint
	and lie outside $\bigcup_{i\in\mathcal O}R_i$. Thus
\[
\left|W\setminus\bigcup_{i\in\mathcal O}R_i\right|\ge |\mathcal E_0|+\sum_{j=1}^{s-1}(|\mathcal E_j|-1)+|\mathcal E_s|=\sum_{j=0}^{s}|\mathcal E_j|-(s-1)=(r-a)-(s-1).
\]
Therefore,
\[
|W|=\left|W\cap\bigcup_{i\in\mathcal O}R_i\right|
+\left|W\setminus\bigcup_{i\in\mathcal O}R_i\right| \ge (a+s)+(r-a)-(s-1)=r+1.
\]
This proves Claim~2 and establishes the required lower bound. Together with the upper bound obtained at the beginning of the proof, we conclude that $\mathrm{v}(J_G)=r+1$.
\end{proof}

\section{The $\mathrm{v}$-number of graphs glued along a free vertex}
\label{sec:clique}

In this section, we study the behavior of the $\mathrm{v}$-number of binomial edge ideals under clique sums. In particular, we focus on the case in which two connected graphs are glued along a common vertex. This situation is closely related to the $*$ operation considered in the preceding section. We first recall the definition of a clique sum and then establish upper and lower bounds for the $\mathrm{v}$-number of the resulting graph.

\begin{Definition}[{\cite[Definition 3.10]{JKS}}]
	Let $G_1$ and $G_2$ be two graphs such that  $G_1 \cap G_2 = K_{\ell}$ and $G_i \neq K_{\ell}$ for $i = 1, 2$, where $K_{\ell}$ is a complete graph on $\ell$ vertices.  The graph $G = G_1 \cup G_2$ is called their clique sum along $K_{\ell}$, denoted by $G_1 \cup_{K_{\ell}} G_2$.  In particular, if $\ell = 1$, the clique sum of $G_1$ and $G_2$ along a vertex $v$ is denoted by $G_1 \cup_v G_2$ for short.
\end{Definition}
When the vertex $v$ is a vertex $f_i$ in $G_i$ of degree one, i.e., a \emph{leaf} of $G_i$  for $i = 1, 2$,  the clique sum $G_1\cup_v G_2$ agrees with the $*$ operation defined in Section~\ref{sec: Fpgraph}. Throughout this section, we assume that $v$ is a free vertex in both graphs.

\begin{Theorem}\label{thm:star-v-upper-bound}
	For each $i\in[2]$, let $G_i$ be a connected graph with at least two vertices. Suppose that $V(G_1)\cap V(G_2)=\{v\}$, where $v$ is a free vertex of $G_1$ and $G_2$. Let $G=G_1\cup_v G_2$. Then for any $T_1\in\mathcal C(G_1)$ and $T_2\in\mathcal C(G_2)$, we have
	\[
	\mathrm{v}_{T_1\cup T_2}(J_G)\leq\mathrm{v}_{T_1}(J_{G_1})+\mathrm{v}_{T_2}(J_{G_2})+1.
	\]
	In particular, $\mathrm{v}(J_G)\leq\mathrm{v}(J_{G_1})+\mathrm{v}(J_{G_2})+1$.
\end{Theorem}
\begin{proof}
	Let $S_i=\KK[x_j,y_j:j\in V(G_i)]$.	For $i=1,2$,  we choose a homogeneous polynomial $f_i\in S_i$ such that
	\[
	(J_{G_i}:f_i)=P_{T_i}(G_i)
	\quad\text{and}\quad
	\deg(f_i)=\mathrm{v}_{T_i}(J_{G_i}).
	\]
	By Lemma \ref{lem:huo}, $f_i\notin P_{T_i}(G_i)$ and $f_i\in P_{U_i}(G_i)$ for all	$U_i\in\mathcal C(G_i)\setminus\{T_i\}$.

Let $T=T_1\cup T_2$ and consider the polynomial $f=x_vf_1f_2$. By Lemma~\ref{cutset}, $T\in\mathcal C(G)$ and $v\notin T$. The component of $G\setminus T$ containing $v$ is formed by joining the two corresponding components of $G_i\setminus T_i$. Its other components are unchanged from the two factors. Hence $P_T(G)\cap S_i=P_{T_i}(G_i)$ for $i=1,2$. As $x_v\notin P_T(G)$ and neither $f_i$ belongs to $P_T(G)$, primality gives $f\notin P_T(G)$.

We next show that $f$ belongs to every minimal prime of $J_G$ other than $P_T(G)$. Let $U\in\mathcal C(G)\setminus\{T\}$.
If $v\in U$, then $x_v\in P_U(G)$, and hence $f\in P_U(G)$. If $v\notin U$, Lemma \ref{cutset} gives
$U=U_1\cup U_2$, where $U_i\in\mathcal C(G_i)$.	Since $U\neq T$, we have $U_i\neq T_i$ for at least one $i$.	For this $i$, we have
\[
f_i\in P_{U_i}(G_i)\subseteq P_U(G).
\]
Therefore, $f\in P_U(G)$. Combining these observations with the minimal prime decomposition of $J_G$, we obtain
\[
(J_G:f)=\bigcap_{U\in\mathcal C(G)}(P_U(G):f)=P_T(G).
\]
Consequently,
\[
\mathrm{v}_T(J_G)\leq\deg(f)
=\mathrm{v}_{T_1}(J_{G_1})
+\mathrm{v}_{T_2}(J_{G_2})+1.
\]
Finally, choosing $T_i\in\mathcal C(G_i)$ such that $\mathrm{v}_{T_i}(J_{G_i})=\mathrm{v}(J_{G_i})$ for $i=1,2$ gives the desired
global upper bound.
\end{proof}

The preceding theorem provides an upper bound by constructing an explicit polynomial whose colon ideal is the desired minimal prime.
	We now turn to a lower bound. The next result treats the case in which the common vertex belongs to the cut set of the resulting graph.
	 In this case,	the local $\mathrm{v}$-number is bounded below by the sum of the corresponding local $\mathrm{v}$-numbers of the two original graphs.

\begin{Theorem}\label{thm:star-local-v-lower-bound}
	For each $i\in[2]$, let $G_i$ be a connected graph with at least two vertices. Suppose that $V(G_1)\cap V(G_2)=\{v\}$, where $v$ is a free vertex of $G_1$ and $G_2$. Let $G=G_1\cup_v G_2$  and $T\in\mathcal C(G)$ with $v\in T$.
	Suppose  $T_i=T\cap(V(G_i)\setminus\{v\})$ for $i\in [2]$.
	Then $T_i\in\mathcal C(G_i)$ and
	\[
	\mathrm{v}_T(J_G)\geq \mathrm{v}_{T_1}(J_{G_1})+\mathrm{v}_{T_2}(J_{G_2}).
	\]
	In particular,
	$\mathrm{v}_T(J_G)\geq\mathrm{v}(J_{G_1})+\mathrm{v}(J_{G_2})$.
\end{Theorem}
\begin{proof} Let  $S_i=\KK[x_j, y_j \mid j\in V(G_i)]$ and $R_i=\KK[x_j,y_j\mid j\in V(G_i)\setminus\{v\}]$ for each $i\in [2]$ and let
	$S=\KK[x_i, y_i\mid i\in V(G)]$ and $R=R_1\otimes_{\KK}R_2$. By Lemma \ref{cutset}, we have $T=T_1\cup T_2\cup\{v\}$, where $T_i\in\mathcal C(G_i)$ and $N_{G_i}(v)\not\subseteq T_i$.  For each $U_i\in\mathcal C(G_i)$, set
	$Q_i(U_i)=P_{U_i}(G_i)\cap R_i$. Since $N_{G_i}(v)$ is a clique, deleting $v$ does not change
		connectivity among the other vertices of $G_i\setminus U_i$.
		Thus $Q_i(U_i)$ is generated by the variables indexed by $U_i$ and
		the minors within components of $G_i\setminus(U_i\cup\{v\})$.
		Applied to $T_1,T_2$, this gives
	\begin{equation}\label{eq:star-target-contraction}
		P_T(G)\cap R=Q_1(T_1)R+Q_2(T_2)R.
	\end{equation}

By Lemma~\ref{lem:huo}, we can choose a $\mathbb Z^{|V(G)|}$-graded homogeneous polynomial $f\in S$ such that $(J_G:f)=P_T(G)$ and $\deg(f)=\mathrm{v}_T(J_G)$.
Since $x_v,y_v\in P_T(G)$ and $f\notin P_T(G)$, we have $\deg_v(f)=0$. Thus $f\in R$.
Let $d_i=\deg_{V(G_i)\setminus\{v\}}(f)$. Then
\begin{equation}\label{eq:star-degree-splitting}
	\deg(f)=d_1+d_2.
\end{equation}
We will show that each $d_i$ is at least the corresponding	local $\mathrm{v}$-number. Fix $i\in [2]$ and let $j$ be the
other index. For each $U_i\in\mathcal C(G_i)\setminus\{T_i\}$, define
\[
W=
\begin{cases}
	U_i\cup T_j\cup\{v\},&\text{if }N_{G_i}(v)\not\subseteq U_i,\\
	U_i\cup T_j,&\text{if }N_{G_i}(v)\subseteq U_i.
\end{cases}
\]
Lemma \ref{cutset} implies that $W\in\mathcal C(G)\setminus\{T\}$
in both cases.  Moreover,
\begin{equation}\label{eq:star-competitor-contraction}
	P_W(G)\cap R=Q_i(U_i)R+Q_j(T_j)R.
\end{equation}
By Lemma~\ref{lem:huo}, $f\in P_W(G)$. Equation~\eqref{eq:star-competitor-contraction}, together with $f\in R$, yields
\begin{equation}\label{eq:star-coefficient-membership}
	f\in Q_i(U_i)R+Q_j(T_j)R
	\quad\text{for each }U_i\in\mathcal C(G_i)\setminus\{T_i\}.
\end{equation}
To obtain  a polynomial in the variables of $G_i$, we pass to the quotient by $Q_j(T_j)$. Let $A_j=R_j/Q_j(T_j)$.  We choose a $\KK$-basis
$\overline b_1,\ldots,\overline b_r$ of the homogeneous component	$(A_j)_{d_j}$. Then the image of $f$ in $R_i\otimes_{\KK}A_j$
can be  written uniquely as
\[
\overline f=\sum_{\ell=1}^{r}g_\ell  \overline b_\ell, \qquad g_\ell\in(R_i)_{d_i}.
\]
By \eqref{eq:star-target-contraction} and $f\notin P_T(G)$,	the image of $\overline f$ in $(R_i/Q_i(T_i))\otimes_{\KK}A_j$ is nonzero.
Thus $g_{\ell_0}\notin Q_i(T_i)$ for at least one index $\ell_0\in[r]$. 	On the other hand, for each $U_i\in\mathcal C(G_i)\setminus\{T_i\}$,
equation~\eqref{eq:star-coefficient-membership} implies that the image of $\overline f$ in $(R_i/Q_i(U_i))\otimes_{\KK}A_j$ is zero.
The linear independence of the $\overline b_\ell$ implies that $g_\ell\in Q_i(U_i)$ for every $\ell$.
In particular, the coefficient $g_{\ell_0}$ satisfies $g_{\ell_0}\notin Q_i(T_i)$  and
$g_{\ell_0}\in Q_i(U_i)$ for each	$U_i\in\mathcal C(G_i)\setminus\{T_i\}$.	Viewed as an element of $S_i$, this homogeneous polynomial satisfies	$g_{\ell_0}\notin P_{T_i}(G_i)$ and $g_{\ell_0}\in P_{U_i}(G_i)$ for all $U_i\in\mathcal C(G_i)\setminus\{T_i\}$.	Therefore,	$(J_{G_i}:g_{\ell_0})=P_{T_i}(G_i)$.
It follows that
\[
d_i=\deg(g_{\ell_0})\geq\mathrm{v}_{T_i}(J_{G_i}).
\]

Since the above argument applies to both $i=1$ and	$i=2$, combining these inequalities with \eqref{eq:star-degree-splitting},
we conclude that
\[
\mathrm{v}_T(J_G)=\deg(f)=d_1+d_2	\geq\mathrm{v}_{T_1}(J_{G_1})	+\mathrm{v}_{T_2}(J_{G_2}),
\]
as required.
\end{proof}

The preceding theorem treats cut sets that contain the common vertex. We now obtain a local lower bound for the remaining cut sets and deduce the global lower bound.

\begin{Theorem}\label{thm:star-global-v-lower-bound}
	For each $i\in[2]$, let $G_i$ be a connected graph with at least two vertices. Suppose that $V(G_1)\cap V(G_2)=\{v\}$, where $v$ is a free vertex of $G_1$ and $G_2$. Let $G=G_1\cup_v G_2$.
		For any $T\in\mathcal C(G)$ with $v\notin T$, set $T_i=T\cap V(G_i)$ and $a_i=\mathrm{v}_{T_i}(J_{G_i})$ for $i\in[2]$. Then
		\[
		\mathrm{v}_T(J_G)\geq
		\max\left\{a_1,a_2,\left\lceil\frac{2(a_1+a_2)}{3}\right\rceil\right\}.
		\]
		In particular, with $s_i=\mathrm{v}(J_{G_i})$ for $i\in[2]$,
	\[
	\mathrm{v}(J_G)\geq \max\left\{s_1,s_2,\left\lceil\frac{2(s_1+s_2)}{3}\right\rceil\right\}.
	\]
\end{Theorem}
\begin{proof}
		Fix $T\in\mathcal C(G)$ with $v\notin T$. By Lemma~\ref{cutset}, $T=T_1\cup T_2$ with $T_i\in\mathcal C(G_i)$ for each $i\in[2]$. Set $n=|V(G)|$. The total $y$-degree $\deg_y(f)$ is the grading that assigns degree one to each $y_u$ and degree zero to each $x_u$. Each minimal prime of $J_G$ is homogeneous for this grading. Lemma~\ref{lem:huo} therefore gives a polynomial $f$ homogeneous for this grading such that
		\[
		(J_G:f)=P_T(G)\qquad\text{and}\qquad d:=\deg(f)=\mathrm{v}_T(J_G).
		\]

	Let
\[
V'_i=V(G_i)\setminus\{v\},\  R_i=\KK[x_j,y_j\mid j\in V'_i\,],\  R=R_1\otimes_{\KK}R_2 \text{ and } S_i=R_i[x_v,y_v].
\]
Thus $S=R[x_v,y_v]$.

By the minimal primary decomposition of $J_G$, we have
\[
f\notin P_T(G),\text{ but }f\in P_W(G)	\text{ for each } W\in\mathcal C(G)\text{ with }\ W\ne T.
\]
Put
\[
r=\deg_v(f),\quad d_i=\deg_{V'_i}(f),\quad k=\deg_y(f).
\]
By the definition of the $\mathbb Z^n$-grading, we have
\[
d=r+d_1+d_2.
\]
Since the involution interchanging $x_u$ and $y_u$ for every $u\in V(G)$ preserves each prime $P_W(G)$, we may assume that
$k\leq\lfloor d/2\rfloor$.

We first specialize the variables corresponding to the common vertex. Let $\varepsilon:S\longrightarrow R$ be the homomorphism given by
\[
\varepsilon(x_v)=1,\quad \varepsilon(y_v)=0,
\]
and put $E_i(U)=\varepsilon(P_U(G_i))$ for $U\in\mathcal C(G_i)$. By the description of the generators of the prime ideals corresponding to cut sets, we have
\[
\varepsilon(P_{U_1\cup U_2}(G))=E_1(U_1)R+E_2(U_2)R,\text{ where } U_i\in\mathcal C(G_i).
\]
Indeed, the relations corresponding to the connected component containing $v$ specialize to $y_u=0$ for $u\ne v$, while the remaining relations involve vertices belonging to only one of the two graphs.

We may further choose $f$ so that its specialization does not belong to the specialized prime corresponding to $T$. To see this, let $w$ be an indeterminate and define
\[
\sigma_w(x_u)=x_u,\quad \sigma_w(y_u)=y_u+wx_u.
\]
Write
\[
\sigma_w(f)=\sum_{q=0}^{k}w^qf_q.
\]
This substitution preserves every extended prime $P_W(G)[w]$.	Extend $\varepsilon$ to fix $w$. Modulo $P_T(G)$, put
	$\rho=\overline y_v/\overline x_v$ and define
	$\psi:R[w]\longrightarrow(S/P_T(G))_{\overline x_v}$ by
	\[
	\psi(w)=\rho,\qquad
	\psi(x_u)=\overline x_u,\qquad
	\psi(y_u)=\overline y_u-\rho\overline x_u\,  \text{ where } u\ne v.
	\]
	The minors involving $v$ give $\psi(y_u)=0$ for the other vertices in its component. The remaining minors are preserved,
	and the variables indexed by $T$ map to zero. Thus $\psi$ annihilates
	$\varepsilon(P_T(G))$. Homogeneity of $f$ in $x_v,y_v$ gives
	\[
	\psi\bigl(\varepsilon(\sigma_w(f))\bigr)=\overline x_v^{-r}\overline f\ne0,
	\]
	since $P_T(G)$ is prime and $x_v,f\notin P_T(G)$. Consequently,
\[
\varepsilon(f_q)\notin\varepsilon(P_T(G))
\]
for some $q$. Replacing $f$ by this $f_q$, we retain its membership in every $P_W(G)$ with $W\ne T$, and its $\mathbb Z^n$-degree remains unchanged. Its new total $y$-degree, again denoted by $k$, satisfies $k\leq\lfloor d/2\rfloor$.

Since $E_1(T_1)R+E_2(T_2)R$ is bihomogeneous with respect to the two $y$-gradings induced by $R_1$ and $R_2$, there exists a bihomogeneous component $g$ of $\varepsilon(f)$, of bidegree $(k_1,k_2)$ with respect to these gradings, such that
\[
g\notin E_1(T_1)R+E_2(T_2)R,\text{ where }  k_1+k_2=k.
\]

We next extract a coefficient that detects the failure of membership in the specialized prime of each factor. Fix $i\in\{1,2\}$ and let $j=3-i$. Choose a $\KK$-basis of $(R_j)_{d_j}$, homogeneous with respect to the $y$-grading, by extending a homogeneous basis of $(E_j(T_j))_{d_j}$. Since $g\notin E_i(T_i)R+E_j(T_j)R$, its expansion with respect to this basis contains a complementary basis element $b$ of $y$-degree $k_j$ whose coefficient does not belong to $E_i(T_i)$. Indeed, if all coefficients corresponding to complementary basis elements belonged to $E_i(T_i)$, then the basis expansion would imply
$g\in E_i(T_i)R+E_j(T_j)R$, a contradiction.

We now recover the dependence on the common vertex by means of a one-parameter substitution. Let  $\Phi_j:S\longrightarrow R[t]$ be the homomorphism that fixes $R_i$ and all $x_u$ for $u\in V'_j$ and is defined by
\[
(x_v,y_v)\mapsto(1,t),\ \ y_u\mapsto y_u+t x_u, \text{ where } u \in V'_j.
\]
Write $H_i(t)\in R_i[t]$ for the coefficient of $b$ in $\Phi_j(f)$ with respect to the chosen basis of $(R_j)_{d_j}$.

At $t=0$, the coefficient of $b$ is precisely the corresponding coefficient in $g$. Hence
\[
H_i(0)\notin E_i(T_i).
\]

We claim that the degree of $H_i(t)$ in $t$ satisfies
\[
e_i:=\deg_t (H_i(t))\le\min\{r+d_j,k-k_j\}=\min\{r+d_j,k_i\}.
\]
To verify this estimate, observe first that, by the $\mathbb Z^n$-homogeneity of $f$, every monomial of $f$ has total degree $r+d_j$ in the variables indexed by $\{v\}\cup V'_j$. Under $\Phi_j$, only these variables can contribute powers of $t$. Therefore,
\[
\deg_t H_i(t)\leq r+d_j.
\]
On the other hand, each occurrence of $t$ arises either from replacing $y_v$ by $t$ or from replacing a factor $y_u$ by $tx_u$ for some $u\in V'_j$. Thus, each factor of $t$ corresponds to a $y$-factor of the original polynomial. Write $H_i(t)=\sum_m c_m t^m$, with $c_m\in R_i$. Assigning weight one to $t$ preserves the total $y$-degree under $\Phi_j$. Since the basis element $b$ has $y$-degree $k_j$ in $R_j$, each nonzero $c_m$ has $y$-degree $k-k_j-m=k_i-m$ in $R_i$. Consequently,
\[
\deg_t H_i(t)\leq k-k_j=k_i.
\]
This proves the claimed estimate.

We next verify that $H_i(t)$ satisfies the required prime-membership conditions. For $U\in\mathcal C(G_i)$, let $Q_i(U,t)$ be the ideal of $R_i[t]$ generated by the images of the generators of $P_U(G_i)$ after substituting $(x_v,y_v)=(1,t)$.
By the explicit generators of the prime ideals corresponding to cut sets, we have
\[
\Phi_j(P_{U\cup T_j}(G))\subseteq Q_i(U,t)R[t]+E_j(T_j)R[t].
\]
Indeed, the generators involving only vertices of $G_i$ map into $Q_i(U,t)R[t]$, and those involving only vertices of $G_j$ map into $E_j(T_j)R[t]$. For a generator involving vertices from both graphs, suppose that $p\in V'_i$ and $q\in V'_j$ belong to the component of $v$ in $G\setminus(U\cup T_j)$. The corresponding relation is transformed into
\[
x_p y_q-x_q(y_p-tx_p),
\]
where $y_q\in E_j(T_j)$ and $y_p-tx_p\in Q_i(U,t)$. This establishes the asserted inclusion.

Now let $U\in\mathcal C(G_i)$ with $U\ne T_i$. Since $U\cup T_j\ne T$, the choice of $f$ gives
\[
f\in P_{U\cup T_j}(G).
\]
Applying $\Phi_j$, we obtain
\[
\Phi_j(f)\in Q_i(U,t)R[t]+E_j(T_j)R[t].
\]
Taking the component of degree $d_j$ in the $R_j$-variables and then the coefficient of the complementary basis element $b$, we obtain
\[
H_i(t)\in Q_i(U,t).
\]
Here we use the fact that the degree-$d_j$ component of $E_j(T_j)$ is $(E_j(T_j))_{d_j}$, which is spanned by the basis elements belonging to the original basis of $(E_j(T_j))_{d_j}$. Hence its coefficient at $b$ is zero. We conclude that
\[
H_i(t)\in Q_i(U,t)\quad\text{for every }U\ne T_i,\text{ and } H_i(0)\notin E_i(T_i).
\]

We finally homogenize $H_i(t)$ with respect to the variables corresponding to the common vertex.
	Write $H_i(t)=\sum_{m=0}^{e_i}c_mt^m$ and set
	\[
	h_i=x_v^{e_i}H_i(y_v/x_v)=\sum_{m=0}^{e_i}c_m x_v^{e_i-m}y_v^m\in S_i.
	\]
	Every nonzero coefficient $c_m$ is homogeneous of degree $d_i$ in $R_i$, so $h_i$ is homogeneous of degree $d_i+e_i$.
Substituting $t=y_v/x_v$ into the above prime-membership conditions gives
\[
h_i\in P_U(G_i)(S_i)_{x_v}\quad\text{for every }U\ne T_i.
\]
Since $v$ is a free vertex of $G_i$, we have
$x_v\notin P_U(G_i)$ for every $U\in\mathcal C(G_i)$. Thus, by contraction from the localization,
\[
h_i\in P_U(G_i)\quad\text{for every }U\ne T_i.
\]
On the other hand,
\[
\varepsilon(h_i)=H_i(0)\notin E_i(T_i),
\]
which implies $h_i\notin P_{T_i}(G_i)$. By the minimal primary decomposition of $J_{G_i}$, it follows that
\[
(J_{G_i}:h_i)=P_{T_i}(G_i).
\]
	Therefore, for each $i\in[2]$,
	\[
	a_i\leq \deg(h_i)=d_i+e_i\leq d_i+r+d_j=d.
	\]
	Moreover, since $e_i\leq k_i$ and $k\leq\lfloor d/2\rfloor$, we have
	\[
	a_1+a_2\leq d_1+d_2+e_1+e_2
	\leq d_1+d_2+k_1+k_2
	=d-r+k\leq d-r+\lfloor d/2\rfloor.
	\]
	Since $2(a_1+a_2)\leq3d$, the local lower bound follows.
	
	For the global bound, choose $T$ such that $\mathrm{v}_T(J_G)=\mathrm{v}(J_G)$. If $v\notin T$, the local bound applies and $s_i\leq a_i$ for each $i$. If $v\in T$, Theorem~\ref{thm:star-local-v-lower-bound} gives $\mathrm{v}_T(J_G)\geq s_1+s_2$, which is at least the claimed maximum.
\end{proof}
It was proved by Bolognini et al. \cite[Theorem 6.1]{BMS} that if $G$ is a bipartite graph with $S/J_G$ Cohen-Macaulay, then $G = H_1 * \cdots * H_r$, where $H_i = F_m$ for some $m \geq 1$ or $H_i = F_{p_1} \circ \cdots \circ F_{p_m}$ for $p_j \geq 3$. Below we obtain sharp upper and lower bound for the $\mathrm{v}$-number of this class of graphs.

\begin{Corollary}\label{cor:cm-bipartite}
	Let $G = H_1 * \cdots * H_r$, where $H_i = F_{p_{i,1}} * \cdots * F_{p_{i,t_i}}$ {\em (type (I))} or $H_i = F_{q_{i,1}} \circ \cdots F_{q_{i,t_i}}$  {\em (type (II))} where  $q_{i,k} \geq 3$ for all $k$. If $H_i$ is of type {\em (I)}, then we set $\lambda_i = |\{j : p_{i,j} \geq 2\}|$, $\mu_i = |\{j : p_{i,j} = 1\}|$ and $s_i = 2\lambda_i + \lfloor \frac{2\mu_i}{3}\rfloor$. If $H_i$ is of type {\em (II)}, then we set $s_i = t_i+1$. For non-negative integers $a, b$, define  $\Phi(a, b) := \max\{a, b, \left\lceil\frac{2(a+b)}{3}\right\rceil \}$. Set $L_{ii} = s_i$ and for $1 \leq i < j \leq r$, recursively define
	\[
	L_{ij} := \underset{i \leq k < j}{\max} \Phi(L_{i,k}, L_{k+1,j}).
	\]
	Then $L_{1,r} \leq \mathrm{v}(J_G) \leq \sum_{i=1}^r s_i + r - 1$.
\end{Corollary}
\begin{proof}
	The lower bound follows by applying \Cref{thm:star-global-v-lower-bound} to every possible decomposition $G = (H_1 * \cdots * H_k) * (H_{k+1}*\cdots *H_r)$. The upper bound follows by repeated application of \Cref{thm:star-v-upper-bound}.
\end{proof}

\begin{Remark}
	Suppose $H_1 = F_{p_1}*\cdots * F_{p_t}$, where $p_i \geq 2$ and $t \geq 2$ and $H_2 = F_1$. Let $G = H_1 * H_2$. Then by \Cref{thm:main1}, 
	\[\mathrm{v}(J_{H_1}) = 2t,\quad \mathrm{v}(J_{H_2}) = 0 \text{\  \  and\ \  } \mathrm{v}(J_G) = 2t + \left\lfloor \frac{2}{3} \right\rfloor = 2t = \max\left\{2t, 0, \left\lceil \frac{4t}{3} \right\rceil\right\},\] which is the lower bound. If $H_1 = F_{p_1}*\cdots *F_{p_r}*F_1, ~H_2 = F_1*F_{q_1}*\cdots *F_{q_s}$ and $G = H_1*H_2$, then again applying \Cref{thm:main1}, we get
	\[
	\mathrm{v}(J_{H_1}) = 2r + \left\lfloor \frac{2}{3} \right\rfloor = 2r,  \quad \mathrm{v}(J_{H_2}) = 2s + \left\lfloor \frac{2}{3} \right\rfloor = 2s \text{\ \  and\ \  } \]
	\[
	\mathrm{v}(J_G) = 2(r+s) +  \left\lfloor \frac{4}{3} \right\rfloor = 2(r+s) + 1 = \mathrm{v}(J_{H_1}) + \mathrm{v}(J_{H_2}) + 1,
	\] which is the upper bound. The above two classes of examples show that for Cohen-Macaulay bipartite graphs, the bounds given in Corollary \ref{cor:cm-bipartite} are sharp.
\end{Remark}

As a final consequence of our bounds on the $\mathrm{v}$-number, we prove that for the class of Cohen-Macaulay bipartite graphs, the $\mathrm{v}$-number is bounded above by the Castelnuovo-Mumford regularity.
\begin{Theorem}
	Let $G$ be a Cohen-Macaulay bipartite graph. Then $\mathrm{v}(J_G) \leq \text{reg}(S/J_G)$.
\end{Theorem}
\begin{proof}
	By \cite[Theorem 6.1]{BMS}, we can write $G = H_1*\cdots *H_r$, where $H_i$ either $F_p$ for some $p \geq 1$ or $F_{p_1} \circ \cdots \circ F_{p_t}$. Then by \cite[Corollary 3.2]{JNR}, $\reg(S/J_G) = \sum_{i=1}^r \reg(S/J_{H_i})$ and by Corollary \ref{cor:cm-bipartite}, $\mathrm{v}(J_G) \leq \sum_{i=1}^r  \mathrm{v}(J_{H_i}) + r-1$. We claim that for each such $H_i$, $\reg(S/J_{H_i}) \geq  \mathrm{v}(J_{H_i}) + 1$. If $H_i = F_1$, then $ \mathrm{v}(J_{H_i}) = 0$ and $\reg(S/J_{H_i}) = 1$. If $H_i = F_p$ for some $p \geq 2$, then $\mathrm{v}(J_{H_i}) = 2$ and $\reg(S/J_{H_i}) = 3$.  Suppose $H_i = F_{p_1} \circ \cdots \circ F_{p_t}$ for some $t \geq 2$. Then by \Cref{thm:fp-circle-vnumber-ge3}, $\mathrm{v}(J_{H_i}) = t+1$. From \cite[Theorem 5.12]{JK2}, it follows that $\reg(S/J_{H_i}) = 2\alpha(J_{H_i}) + 2m(\Gamma_{H_i}) + t$, where  $\alpha(J_{H_i})=|\{j : 2 \le j \le t - 1 \text{ and } p_j \ge 4\} \sqcup \{1, t\}|,$  $\Gamma_{H_i}$ is the graph on the vertex set $\{2, \dots, t-1\}$ with  edge set $\{\{i, i+1\} : 2 \le i \le t-2, p_i = p_{i+1} = 3\}$ and $m(\Gamma_{H_i})$ is  the matching number of $ \Gamma_{H_i}$. Since $t \geq 2$, it is clear from the definition of these invariants that either $\alpha(J_{H_i}) \geq 1$ or $m(\Gamma_{H_i}) \geq 1.$ This shows that $\mathrm{v}(J_{H_i}) + 1 \leq \reg(S/J_{H_i})$.
\end{proof}

It is to be noted that main theorems of this section are not only about v-number of Cohen-Macaulay bipartite graphs, but about v-number of clique-sum of two graphs along a vertex. Below, we exhibit examples to show that the bounds given in Theorems \ref{thm:star-v-upper-bound}, \ref{thm:star-local-v-lower-bound} and 
\ref{thm:star-global-v-lower-bound} are  sharp in general.
\begin{Example}\label{ex:star-global-v-lower-bound}
	\begin{itemize}
		\item[(i)]
			Let $G_1$ be obtained by attaching an edge to a triangle, and let $G_2$ be obtained by attaching a path of length three to a triangle. Let $G=G_1\cup_v G_2$, where $v$ is a leaf of both graphs, as shown in Figure~\ref{fig:free-vertex-gluings}(a). Using Macaulay2~\cite{GS}, we obtain
			\[
			(\mathrm{v}(J_{G_1}),\mathrm{v}(J_{G_2}),\mathrm{v}(J_G))=(1,2,4).
			\]
			Thus $\mathrm{v}(J_G)=\mathrm{v}(J_{G_1})+\mathrm{v}(J_{G_2})+1$.
		
		\item[(ii)]
			Let $G_1$ and $G_2$ each be obtained by attaching an edge to a triangle. Let $G=G_1\cup_v G_2$, where $v$ is the common leaf shown in Figure~\ref{fig:free-vertex-gluings}(b). Let $a,b$ be the neighbors of $v$. All other vertices are free,
			and $v$ cannot occur with either neighbor in a cut set. Thus each	cut set other than $\{v\}$ is empty or contains $a$ or $b$.
			Hence $f_{ab}\in P_U(G)$ for $U\ne\{v\}$, while $f_{ab}\notin P_{\{v\}}(G)$	since $a,b$ lie in distinct components of $G\setminus\{v\}$. 
			By Lemma~\ref{lem:huo}, $(J_G:f_{ab})=P_{\{v\}}(G)$. Each $G_i$ has a unique nonempty cut set, namely its attachment vertex, whose $x$-variable separates  $P_\emptyset(G_i)$. Hence $\mathrm v(J_{G_i})=\mathrm v_\emptyset(J_{G_i})=1$,
			and Theorems~\ref{thm:star-local-v-lower-bound} and	\ref{thm:star-global-v-lower-bound} give
			$\mathrm v_{\{v\}}(J_G)=\mathrm v(J_G)=2$.

		\item[(iii)]
			Let $G_1$ be the graph represented by the solid edges in Figure~\ref{fig:free-vertex-gluings}(c), and let $G_2$ be the path of length three represented by the dashed edges. Set $G=G_1\cup_v G_2$. Using Macaulay2, we obtain
			\[
			(\mathrm{v}(J_{G_1}),\mathrm{v}(J_{G_2}),\mathrm{v}(J_G))=(4,2,5).
			\]
			Thus the global lower bound is $4$, while $\mathrm{v}(J_G)=5<\mathrm{v}(J_{G_1})+\mathrm{v}(J_{G_2})=6$.
	\end{itemize}
	
	\vspace{0.7cm}
	\setlength{\intextsep}{3pt}
	\begin{figure}[H]
		\centering
		\begin{tikzpicture}[
			x=1cm, y=1cm, line width=0.65pt, line cap=round, line join=round,
			dashed edges/.style={dash pattern=on 2.6pt off 1.6pt},
			panel label/.style={anchor=base,inner sep=0pt,font=\normalfont}
			]
			\begin{scope}
				\coordinate (lt) at (-0.50,1.68);
				\coordinate (rt) at ( 0.50,1.68);
				\coordinate (t)  at (0,0.88);
				\coordinate (v)  at (0,0.44);
				\coordinate (s1) at (0,0);
				\coordinate (s2) at (0,-0.44);
				\coordinate (b)  at (0,-0.88);
				\coordinate (lb) at (-0.50,-1.68);
				\coordinate (rb) at ( 0.50,-1.68);
				\draw[dashed edges] (t)--(lt)--(rt)--cycle (t)--(v);
				\draw (v)--(s1)--(s2)--(b) (b)--(lb)--(rb)--cycle;
				\foreach \pt in {lt,rt,t,v,s1,s2,b,lb,rb}
				\fill (\pt) circle[radius=1.7pt];
				\node[right=2pt] at (v) {$v$};
				\node[panel label] at (0,-2.16) {(a)};
			\end{scope}
			
			\begin{scope}[xshift=3.35cm]
				\coordinate (lt) at (-0.50,1.68);
				\coordinate (rt) at ( 0.50,1.68);
				\coordinate (t)  at (0,0.88);
				\coordinate (v)  at (0,0);
				\coordinate (b)  at (0,-0.88);
				\coordinate (lb) at (-0.50,-1.68);
				\coordinate (rb) at ( 0.50,-1.68);
				\draw[dashed edges] (t)--(lt)--(rt)--cycle (t)--(v);
				\draw (v)--(b) (b)--(lb)--(rb)--cycle;
				\foreach \pt in {lt,rt,t,v,b,lb,rb}
				\fill (\pt) circle[radius=1.7pt];
				\node[right=2pt] at (v) {$v$};
				\node[panel label] at (0,-2.16) {(b)};
			\end{scope}
			
			\begin{scope}[xshift=8.85cm]
				\coordinate (r) at (0,1.68);
				\coordinate (q) at (0,1.14);
				\coordinate (p) at (0,0.60);
				\coordinate (v) at (0,0.06);
				\coordinate (b1) at (-0.94,-0.68);
				\coordinate (b2) at ( 0.94,-0.68);
				\coordinate (u1) at (-0.94,-1.68);
				\coordinate (u2) at ( 0.94,-1.68);
				\coordinate (c1) at (-1.98,-0.68);
				\coordinate (c2) at ( 1.98,-0.68);
				\coordinate (d1) at (-2.68,-0.17);
				\coordinate (e1) at (-2.68,-1.19);
				\coordinate (d2) at ( 2.68,-0.17);
				\coordinate (e2) at ( 2.68,-1.19);
				\draw[dashed edges] (v)--(p)--(q)--(r);
				\draw (b1)--(b2)--(u2)--(u1)--cycle (b1)--(v)--(b2);
				\draw (b1)--(c1)--(d1) (c1)--(e1)
				(b2)--(c2)--(d2) (c2)--(e2);
				\foreach \pt in {r,q,p,v,b1,b2,u1,u2,c1,c2,d1,e1,d2,e2}
				\fill (\pt) circle[radius=1.7pt];
				\node[right=2pt] at (v) {$v$};
				\node[panel label] at (0,-2.16) {(c)};
			\end{scope}
		\end{tikzpicture}
		\par\vspace{3mm}
		\caption{}\label{fig:free-vertex-gluings}
	\end{figure}
\end{Example}

\medskip
\hspace{-6mm} {\bf Acknowledgment}

\vspace{3mm}
\hspace{-6mm}
This research was supported by the National Natural Science Foundation of China (No. 12471246). Part of this work was carried out during the third author's visit to the International Center for Research in Mathematics and Postgraduate Training (ICRTM), affiliated with the Institute of Mathematics at the Vietnam Academy of Science and Technology, through the ICRTM-TWAS Visiting Program. She expresses her sincere gratitude for the financial support and warm hospitality received during this period.The authors gratefully acknowledge the use of Macaulay2~\cite{GS} in the computational investigations leading to this work.

\vskip 3mm \noindent
\textbf{AI Disclosure}

\vskip 3mm \noindent
The authors obtained all results, except Theorem \ref{thm:star-global-v-lower-bound} and Corollary \ref{cor:cm-bipartite}, without any help of AI. Google Gemini was used to refine the proof of Theorem \ref{thm:star-global-v-lower-bound}; for Corollary  \ref{cor:cm-bipartite},  the authors already had a version of this corollary but used ChatGPT to get the current, improved version. The authors also used ChatGPT to do language correction and typographical errors.

\medskip
\hspace{-6mm} {\bf Author contributions}

\vspace{3mm}
\hspace{-6mm} All authors contributed equally to this work.

\medskip
\hspace{-6mm} {\bf Conflict of interest}

\vspace{3mm}
\hspace{-6mm}  The authors declare that they have no conflicts of interest.


\end{document}